\documentclass[a4paper,10pt]{article}
\usepackage[margin=1.2in]{geometry}
\usepackage{bm}
\usepackage{mathrsfs}
\usepackage[plain]{algorithm}
\usepackage{algorithmic}
\usepackage{enumitem}
\usepackage{tikz}
\usepackage{booktabs}
\usepackage{amsmath,amssymb,amsthm}
\usepackage{graphicx,epstopdf}
\usepackage{placeins}
\usepackage[font=small, labelfont=bf, textfont=it]{caption}
\usepackage[hidelinks]{hyperref}
\usepackage{tabularx, multirow}
\usepackage{yhmath}

\floatstyle{plaintop}
\restylefloat{algorithm}
\usepackage{cite}

\hypersetup{
    colorlinks=true,
    linkcolor=blue,
    filecolor=blue,
    urlcolor=blue,
    citecolor=blue,
    pdftitle={Accelerating Brinkman flow computations using dual-space kernel splitting},
    pdfauthor={Erik Boström and Ludvig af Klinteberg},
    pdfkeywords={Brinkman flow, Brinkmanlet, kernel splitting, dual-space multilevel kernel-splitting framework, Ewald summation, prolate spheroidal wave functions},
    }

\newcommand*\samethanks[1][\value{footnote}]{\footnotemark[#1]}

\title{Accelerating Brinkman flow computations using dual-space kernel splitting}
\author{
    Erik Bostr\"om\thanks{Department of Business and Mathematics, M\"alardalen University, 72220 V\"aster\aa s, Sweden (\em \{erik.bostrom, ludvig.af.klinteberg\}@mdu.se)}\hphantom{\textsuperscript{$*$}}\textsuperscript{,}\thanks{Corresponding author.}\hphantom{\textsuperscript{$\dagger$}}
    and Ludvig af Klinteberg\samethanks[1]
    }
\date{}

\graphicspath{{./}{figures/}}

\newcommand{\R}{\mathbb{R}}

\newcommand{\bx}{\bm{x}}

\newcommand{\by}{\bm{y}}

\newcommand{\bk}{\bm{k}}

\newcommand{\bu}{\bm{u}}
\newcommand{\bv}{\bm{v}}

\newcommand{\bzero}{\bm{0}}

\newcommand{\bp}{\bm{p}}
\renewcommand{\d}{\mathrm{d}}

\renewcommand{\i}{\mathrm{i}}

\renewcommand{\O}{\mathcal{O}}
\newcommand{\truncrad}{\tilde{C}}
\renewcommand{\hat}{\widehat}

\newtheorem{lemma}{Lemma}

\newtheorem{proposition}{Proposition}
\newtheorem{remark}{Remark}

\theoremstyle{remark}
\theoremstyle{definition}

\newtheorem{definition}{Definition}

\newcolumntype{C}{>{\centering\arraybackslash}X}

\newif\ifjournal
\journalfalse

\begin{document}
\maketitle
\begin{abstract}
The Brinkman equations, or the modified Stokes equations, are commonly used to model flow in porous media and also arise in implicit-explicit time stepping of the Navier--Stokes equations. We present a kernel-splitting approach for fast summation of Brinkmanlet potentials, both within the dual-space multilevel kernel-splitting (DMK) framework and for fast Ewald summation. In two and three dimensions, we give conditions under which mollifiers used for Laplace kernel splitting can be converted into modified biharmonic mollifiers, from which the Brinkmanlet splitting is derived, and apply this construction to Gaussians and to prolate spheroidal wave functions (PSWFs). For the Gaussian splitting in three dimensions, we prove the residual-kernel bound suggested by Nguyen et al., and we extend the window correction of Bagge and Tornberg, which we use both for free-space kernel truncation and for evaluating the real-space residual kernel. To ensure accurate evaluation for both small and large values of the Brinkman parameter $\lambda$, the inverse screening length, we use Taylor expansions near the Stokes limit and evaluate the sharply varying part of the residual kernel analytically in the strongly screened regime. We show that a single parameter set per tolerance, independent of $\lambda$, suffices for both DMK and fast Ewald summation. Numerical tests in three dimensions confirm that these $\lambda$-independent parameters remain accurate from the Stokes limit to the strongly screened regime. Timing experiments show performance comparable to that of a benchmarked Stokes implementation.
\end{abstract}

\bigskip

{\setlength{\emergencystretch}{1em}
\par}

\section{Introduction}
\label{sec:intro}

The incompressible Brinkman equations in $\R^d$, $d\in\{2,3\}$, are given by
\begin{align}\label{eq:Brinkman_equations}
\begin{split}
-(\Delta-\lambda^2)\bu+\nabla p &= \bm f,\\
\nabla\cdot\bu &= 0,
\end{split}
\end{align}
where $\bu:\mathbb R^d\to\mathbb R^d$ is the velocity field,
$p:\mathbb R^d\to\mathbb R$ is the pressure, and
$\bm f:\mathbb R^d\to\mathbb R^d$ is the force density, with distributional
forcing allowed in the point-force case. The parameter $\lambda>0$ is an
inverse hydrodynamic screening length and introduces the linear resistance term
$\lambda^2\bu$, often interpreted as Darcy drag in porous-media
models~\cite{brinkmanCalculationViscousForce1949,durlofskyAnalysisBrinkmanEquation1987,cortezComputationThreedimensionalBrinkman2010}.
In the limit $\lambda\to0$, this resistance term vanishes and
\eqref{eq:Brinkman_equations} reduces to the Stokes equations.
In the opposite limit, $\lambda\to\infty$, the rescaled velocity $\bv=\lambda^2\bu$ satisfies, to leading order,
the Darcy-type system $\bv+\nabla p=\bm f$, $\nabla\cdot\bv=0$.
The Brinkman equations are used to describe flow in porous and heterogeneous media, including the endothelial glycocalyx, biofilms, and blood clots\cite{damianoMotionSphereStokes2004,kapellosHierarchicalSimulatorBiofilm2007,leidermanGrowFlowSpatialtemporal2011}, and appear in regularized-force simulations and microswimmer
models\cite{cortezComputationThreedimensionalBrinkman2010,leshanskyEnhancedLowReynoldsnumberPropulsion2009,almoteriMicroswimmerCollectiveDynamics2025,guzman-lastraMicroswimmerLocomotionHydrodynamics2025}. Equations of the form \eqref{eq:Brinkman_equations} also arise after time discretization of the Navier--Stokes equations using an implicit-explicit scheme\cite{greengardIntegralEquationApproach1998,afklintebergFastIntegralEquation2020,ascherImplicitExplicitMethodsTimeDependent1995}.

The present work focuses on the fast evaluation of Brinkmanlet potentials. For point forces, the source distribution has the form $\bm f(\bx)=\sum_{j=1}^N \bm\rho_j\delta(\bx-\by_j)$, where $\delta$ is the $d$-dimensional Dirac delta distribution. Let \(S_\lambda\) denote the tensor-valued Brinkmanlet, i.e., the free-space fundamental
solution of \eqref{eq:Brinkman_equations} for a point-force right-hand side, with decay at infinity. For source points $\by_j$ with strengths $\bm\rho_j$ and target points $\bx_i$, the potential at each target is evaluated as
\begin{align}\label{eq:Brinkman_sum}
\bu(\bx_i)
=
\sum_{j=1}^N
S_\lambda(\bx_i-\by_j)\,\bm\rho_j,
\qquad i=1,\ldots,M.
\end{align}
We assume that the sources and targets lie in the unit box centered at the origin,
$\Omega=[-1/2,1/2)^d$, and also consider the periodic version of \eqref{eq:Brinkman_sum},
\begin{align}\label{eq:Brinkman_sum_periodic}
\bu(\bx_i)
=
\sum_{\bp\in\mathbb Z^d}\sum_{j=1}^N{\vphantom{\sum}}'
S_\lambda(\bx_i-\by_j+\bp)\,\bm\rho_j,
\qquad i=1,\ldots,M,
\end{align}
where the prime indicates that the term with $\bx_i-\by_j+\bp = \bzero$ is omitted. Since
$S_\lambda$ decays only as $|\bx|^{-d}$, we assume that the total force is zero,
$\sum_{j=1}^N\bm\rho_j=\bzero$, so that the sum converges absolutely.
Sums of the form \eqref{eq:Brinkman_sum} arise in particle models\cite{howellsDragDueMotion1974,nguyenFastMethodCompute2016} and after discretizing surface, filament, or volume force distributions\cite{jiangIntegralEquationMethods2012,hoThreedimensionalModelFlagellar2019,leidermanSwimmingTwodimensionalBrinkman2016,cortezComputationThreedimensionalBrinkman2010,greengardIntegralEquationApproach1998,afklintebergFastIntegralEquation2020}. Direct evaluation requires $\mathcal O(MN)$ work, or $\mathcal O(N^2)$ when the numbers of targets and sources are comparable. This becomes expensive for large systems, and since the Brinkmanlet decays only algebraically, every source contributes at every target and interactions cannot simply be truncated. Fast summation methods reduce this cost to $\mathcal O(N^\alpha)$ with $1\le\alpha<2$ at a prescribed accuracy\cite{beatsonShortCourseFast1997}.

Kernel splitting is a standard route to fast summation. The Brinkmanlet can be split as
\begin{align}
S_\lambda = M_{S_\lambda}^\sigma + R_{S_\lambda}^\sigma ,
\end{align}
where $M_{S_\lambda}^\sigma:=S_\lambda*\gamma_\sigma$ is the mollified kernel associated with a mollifier $\gamma_\sigma$ with smoothing length $\sigma$, and $R_{S_\lambda}^\sigma:=S_\lambda-M_{S_\lambda}^\sigma$ is the residual kernel. For the periodic sum \eqref{eq:Brinkman_sum_periodic}, the splitting leads to a decomposition into a far-field part, a local part, and a self-interaction correction,
\begin{align}
     \bu(\bx_i) = \bu^{\mathrm{far}}(\bx_i) + \bu^{\mathrm{local}}(\bx_i) + \bu^{\mathrm{self}}(\bx_i),
\end{align}
where
\begin{align}\label{eq:split_terms}
\begin{aligned}
    \bu^{\mathrm{far}}(\bx_i) &= \sum_{\bp\in\mathbb Z^d}\sum_{j=1}^N M_{S_\lambda}^\sigma(\bx_i-\by_j+\bp)\,\bm\rho_j=\sum_{\bk\neq\bzero} \widehat M_{S_\lambda}^\sigma(\bk)\,\widehat{\bm\rho}(\bk)\,e^{\i\bk\cdot\bx_i},\\
    \bu^{\mathrm{local}}(\bx_i) &= \sum_{\bp\in\mathbb Z^d}\sum_{j=1}^N{\vphantom{\sum}}' R_{S_\lambda}^\sigma(\bx_i-\by_j+\bp)\,\bm\rho_j,\\
    \bu^{\mathrm{self}}(\bx_i) &= -\Bigl(\lim_{\bx\to\bzero}M_{S_\lambda}^\sigma(\bx)\Bigr)\bm\rho_i .
\end{aligned}
\end{align}
Here $\bk\in2\pi\mathbb Z^d$, $\widehat{\bm\rho}(\bk)=\sum_{j=1}^N\bm\rho_j e^{-\i\bk\cdot\by_j}$, and the zero mode vanishes since $\widehat{\bm\rho}(\bzero)=\sum_{j=1}^N\bm\rho_j=\bzero$. The self-interaction correction is present only when the target coincides with a source, $\bx_i=\by_i$, and removes the contribution of that source from the far-field sum. In free space,
the sums over $\bp$ are omitted.
Since $\widehat M_{S_\lambda}^\sigma$ decays rapidly, the far-field sum $\bu^{\mathrm{far}}$ is evaluated efficiently in Fourier space. The residual kernel $R_{S_\lambda}^\sigma$ is localized, so the local sum $\bu^{\mathrm{local}}$ involves only nearby sources and is evaluated directly in physical space. This dual-space idea originates in Ewald summation for electrostatic lattice sums~\cite{ewaldBerechnungOptischerUnd1921} and underlies many modern particle methods\cite{hockneyComputerSimulationUsing1988,dardenParticleMeshEwald1993,essmannSmoothParticleMesh1995,toukmajiEwaldSummationTechniques1996}. For periodic Stokes flow, such splittings go back to Hasimoto\cite{hasimotoPeriodicFundamentalSolutions1959} and Beenakker\cite{beenakkerEwaldSumRotnePrager1986}; see also\cite{pozrikidisComputationPeriodicGreens1996,saintillanSmoothParticlemeshEwald2005}. For approximately uniformly distributed particles, Ewald methods accelerated by the fast Fourier transform typically reduce the cost to $\mathcal O(N\log N)$~\cite{lindboSpectrallyAccurateFast2010,lindboSpectralAccuracyFast2011,baggeFastEwaldSummation2023,bostromFastEwaldSummation2026}. Ewald methods are most naturally associated with periodic problems, but they also apply to free-space problems when the Fourier-space contribution is evaluated with the truncated-kernel method of Vico et al.\cite{vicoFastConvolutionFreespace2016}. Another important fast summation approach for such problems is the fast multipole method (FMM), which combines kernel-specific multipole and local expansions with an adaptive tree to achieve $\mathcal O(N)$ complexity\cite{greengardFastAlgorithmParticle1987,tornbergFastMultipoleMethod2008,martinssonFastDirectSolvers2019}. The dual-space multilevel kernel-splitting framework (DMK) of Jiang and Greengard~\cite{jiangDualspaceMultilevelKernelsplitting2025} combines kernel splitting, Fourier-space diagonalization, and multilevel summation\cite{brandtMultilevelMatrixMultiplication1990} on an adaptive tree, as in the FMM. Whereas Ewald summation uses a single splitting into local and far-field contributions, DMK uses a telescoping hierarchy of scale-dependent kernels, as in\cite{skeelMultipleGridMethods2002,hardyMultilevelSummationElectrostatic2009}. These consist of a smooth coarsest-level interaction, a sequence of intermediate corrections, and a finest-level residual kernel that is evaluated locally. For fixed accuracy and a bounded number of particles per leaf box of the tree, the summation stage has adaptive $\mathcal O(N)$ complexity. Unlike the classical FMM, DMK requires no kernel-specific expansions. The kernel enters only through its Fourier transform and the residual kernel, so the structure of the algorithm is largely kernel- and dimension-independent\cite{jiangDualspaceMultilevelKernelsplitting2025}.

For Stokes flow, af Klinteberg et al.~\cite{afklintebergFastSummationStokes2026} showed that an efficient splitting of the biharmonic kernel directly yields efficient kernel splittings for the Stokeslet, stresslet, and
elastic kernels in the DMK framework. In DMK, both Gaussian mollifiers and mollifiers based on prolate spheroidal wave functions (PSWFs) have been used to construct such splittings. In particular, PSWF-based splittings improve on Gaussian
splittings through their near-optimal simultaneous localization in physical and Fourier space\cite{slepianProlateSpheroidalWave1961,slepianCommentsFourierAnalysis1983}, reducing the real-space support and Fourier bandwidth required for a prescribed accuracy
\cite{jiangDualspaceMultilevelKernelsplitting2025,afklintebergFastSummationStokes2026,bostromFastEwaldSummation2026}. For Brinkman flow, Nguyen et al.~\cite{nguyenFastMethodCompute2016} developed a Gaussian-specific Ewald splitting for triply periodic point forces and regularized force distributions.

The present work extends the kernel-splitting approach of
\cite{afklintebergFastSummationStokes2026} to Brinkman flow. We represent the Brinkmanlet in terms of a modified biharmonic kernel and construct the splitting from this representation, which leads to both an adaptive DMK method and a single-grid fast Ewald method. The construction separates the kernel from the choice of mollifier, so that both Gaussian and compactly supported PSWF mollifiers can be used. This generalizes the Gaussian Ewald method of Nguyen et al.\cite{nguyenFastMethodCompute2016}.

The Brinkman case introduces additional challenges compared with the Stokes case. First, a compactly supported residual kernel requires an entire Fourier transform. In addition to the singularity at $k=0$ present for Stokes, the Fourier transform of the modified biharmonic kernel has poles at $k=\pm\i\lambda$, which mollifiers designed for the Laplace kernel do not cancel.
Second, the splitting should remain well conditioned as $\lambda\to0$, where the Brinkmanlet approaches the Stokeslet in three dimensions, and does so after removing a spatially constant tensor in two dimensions (see Remark~\ref{rem:modified_biharmonic_stokes_limit}). Finally, numerical evaluation requires special treatment for both small and large values of the Brinkman parameter $\lambda$.

The main contributions of this paper are:
\begin{itemize}
\item A general dual-space kernel-splitting theory for the Brinkmanlet in two and three dimensions. The
construction gives conditions under which modified biharmonic mollifiers cancel the singularities at $k=0$ and $k=\pm\i\lambda$, and converts Laplace mollifiers into such mollifiers. Within this class,
the framework includes both Gaussian and compactly supported PSWF mollifiers,
where the Gaussian choice gives the splitting of Nguyen et
al.~\cite{nguyenFastMethodCompute2016}.
For the Gaussian and PSWF choices considered here, small-parameter expansions
and analytical evaluation of the sharply varying terms provide stable
numerical evaluation across the tested $\lambda$ values.
In three dimensions, we prove that the Gaussian residual kernel is bounded by its Stokes limit for $|\bx|\ge\sigma$, which makes the truncation estimate of Nguyen et al. rigorous.

\item Two fast summation methods based on the same Brinkman splitting: an adaptive
DMK method and a single-grid fast Ewald method. For free-space evaluation,
we extend the window correction of Bagge and
Tornberg~\cite{baggeFastEwaldSummation2023} to the modified biharmonic kernel,
which improves the Fourier decay of the windowed kernel.

\item Practical parameter selection and numerical validation for the Gaussian
and PSWF splittings. Calibrated parameter sets are provided and verified in three dimensions for
both DMK and fast Ewald summation over a wide range of problem sizes and
Brinkman parameters, from the Stokes limit to the strongly screened regime. In both methods, the Brinkman implementation and its PSWF parameters can also be used for Stokes potentials. Timing experiments for DMK show performance comparable to
the corresponding Stokes implementation, with only a small additional setup
cost.
\end{itemize}

The paper is organized as follows. Section~\ref{sec:matprel} introduces notation and
PSWF preliminaries. Section~\ref{sec:Brinkmanlet} reviews the Brinkmanlet and its
modified biharmonic representation, and introduces the single-level and multilevel
kernel splittings. Section~\ref{sec:modified_biharmonic_mollifiers} develops a general
theory for modified biharmonic mollifiers, and Section~\ref{sec:windowed_kernel}
introduces the windowed kernel and its free-space correction. Kernel estimates and
truncation errors are discussed in Section~\ref{sec:truncation_error_estimates}.
Section~\ref{sec:mollifier_choices} specializes the framework to Gaussian and PSWF
mollifiers, including their evaluation for small and large $\lambda$. The DMK and fast
Ewald algorithms and their parameters are given in Section~\ref{sec:parameter_selection}.
Numerical results are presented in Section~\ref{sec:numerical_results}, with concluding
remarks in Section~\ref{Conclusions}. Proofs and analytic expressions are collected in
the appendices.

\section{Mathematical preliminaries}
\label{sec:matprel}

We write $|\bv|=(\sum_{j=1}^d |v_j|^2)^{1/2}$ for the Euclidean length
of a vector $\bv\in\mathbb C^d$.
For a vector-valued function $\bu$ sampled at target points
$\bx_1,\ldots,\bx_M$, we use the $2$-norm over these points,
$\|\bu\|_2=(\sum_{i=1}^M |\bu(\bx_i)|^2)^{1/2}$.

For $\bx\in\mathbb R^d$ we write $r:=|\bx|$, and for a Fourier variable
$\bk\in\mathbb R^d$ we write $k:=|\bk|$. If $f$ is radial, we use
$f(\bx)$ for the function on $\mathbb R^d$ and $f(r)$ for its
representation as a function of the radial variable $r$.
Spatial differential operators act on $f(\bx)$, while primes denote
ordinary derivatives of $f(r)$ with respect to $r$. We use the same
convention for $\widehat f(\bk)$ and its radial representation $\widehat f(k)$
in Fourier space.

We write $\mathbb I$ for the $d\times d$ identity
tensor and $\otimes$ for the tensor product. For a radial function $f$ that is twice differentiable for $r>0$, the gradient, the
Laplacian, and the Hessian are given by
\begin{align}
\nabla f(\bx)
&=
\frac{\bx}{r}f'(r),
\label{eq:raddiff1}\\
\Delta f(\bx)
&=
f''(r)+\frac{d-1}{r}f'(r),
\label{eq:raddiff2}\\
\nabla\otimes\nabla f(\bx)
&=
\left(\frac{\mathbb I}{r}-\frac{\bx\otimes\bx}{r^3}\right)f'(r)
+
\frac{\bx\otimes\bx}{r^2}f''(r).
\label{eq:raddiff3}
\end{align}

Throughout the paper, the Fourier transform of $f:\mathbb R^d\to\mathbb C$ and its inverse are
\begin{align}\label{eq:Fourier_integrals}
\hat f(\bk)
&:=
\int_{\mathbb R^d} f(\bx)e^{-\i\bk\cdot\bx}\,\d\bx,
\qquad
f(\bx)
=
\frac{1}{(2\pi)^d}\int_{\mathbb R^d}\hat f(\bk)e^{\i\bk\cdot\bx}\,\d\bk,
\end{align}
where the transforms are interpreted in the sense of tempered distributions when needed. With this convention,
\begin{align}
\widehat{f*g}(\bk)
&=
\hat f(\bk)\hat g(\bk),
\qquad
\widehat{\partial_{x_j}f}(\bk)
=
\i k_j\hat f(\bk),
\qquad
\widehat{\Delta f}(\bk)
=
-k^2\hat f(\bk).
\end{align}

If $f$ is radial, then $\hat f$ is also radial, and the Fourier transform
reduces to a dimension-dependent Hankel-type transform. We denote this
radial transform and its inverse by $\mathcal H_d$ and $\mathcal H_d^{-1}$,
respectively:
\begin{align}
\mathcal H_d[f](k)
=
\hat f(k)
&=
\begin{cases}
\displaystyle
2\pi\int_0^\infty f(r)J_0(kr)\,r\,\d r, & d=2,\\[8pt]
\displaystyle
4\pi\int_0^\infty f(r)\frac{\sin(kr)}{kr}\,r^2\,\d r, & d=3,
\end{cases}
\label{eq:radFT}
\\[6pt]
\mathcal H_d^{-1}[\hat f](r)
=
f(r)
&=
\begin{cases}
\displaystyle
\frac{1}{2\pi}\int_0^\infty \hat f(k)J_0(kr)\,k\,\d k, & d=2,\\[8pt]
\displaystyle
\frac{1}{2\pi^2}\int_0^\infty \hat f(k)\frac{\sin(kr)}{kr}\,k^2\,\d k,
& d=3.
\end{cases}
\label{eq:radIFT}
\end{align}
The function $\hat f(k)$ denotes the $d$-dimensional Fourier transform
written as a function of the radial variable $k=|\bk|$. If the radial
transform has an analytic continuation, we use the same notation
$\hat f(z)$ for its extension to complex $z$. The function $J_\nu$ denotes the Bessel function of the first kind of order
$\nu$, while $K_\nu$ denotes the corresponding modified Bessel function of the
second kind.

By the Paley--Wiener theorem, a radial distribution $f$ is supported in the closed ball
$B_{r_c}(0):=\{\bx\in\mathbb R^d:|\bx|\leq r_c\}$ if and only if $\widehat f$ extends
to an even entire function satisfying
\begin{align}\label{eq:radial_paley_wiener_bound}
|\widehat f(z)|
\leq
C(1+|z|)^N e^{r_c|\operatorname{Im}z|},
\qquad z\in\mathbb C,
\end{align}
for some $C<\infty$ and integer $N\geq0$\cite[Theorem~7.3.1]{hormanderAnalysisLinearPartial2003}.

\subsection{Prolate spheroidal wave functions}
\label{sec:pswf_preliminaries}

For a parameter $c>0$, the prolate spheroidal wave functions
(PSWFs) of order zero are eigenfunctions of the finite Fourier
operator~\cite{slepianProlateSpheroidalWave1961,osipovProlateSpheroidalWave2013}
\begin{align}\label{eq:PSWF_integral}
\lambda_j\psi_j^c(x)
&=
\int_{-1}^{1}\psi_j^c(t)e^{\i cxt}\,\d t,
\qquad j=0,1,\ldots,\qquad x\in\mathbb R,
\end{align}
where $\lambda_j$ is the corresponding eigenvalue.

The representation \eqref{eq:PSWF_integral} extends $\psi_j^c$ from the real
line to an entire function of the complex variable $z$. Moreover, it shows that
$\psi_j^c$ is of exponential type $c$, since
\begin{align}
|\psi_j^c(z)|
&\le
\frac{1}{|\lambda_j|}
\int_{-1}^{1}
|\psi_j^c(t)| e^{c|\operatorname{Im} z| |t|}\,\d t
\le
C_j e^{c|\operatorname{Im} z|},
\qquad z\in\mathbb C,
\end{align}
where $C_j=|\lambda_j|^{-1}\int_{-1}^{1}|\psi_j^c(t)|\,\d t$.
This bound has the same form as \eqref{eq:radial_paley_wiener_bound}, with
$r_c=c$ and $N=0$.
The growth bound holds for all $j$, but the Paley--Wiener theorem also requires an
even extension. This holds for $\psi_0^c$, which is an even function.

The first PSWF, $\psi_0^c$, is optimally concentrated in real and Fourier space
in the sense of Slepian's concentration problem~\cite{slepianProlateSpheroidalWave1961,slepianCommentsFourierAnalysis1983,osipovProlateSpheroidalWave2013}.
More precisely, among functions bandlimited to $[-c,c]$, it maximizes the
fraction of $L^2$ energy contained in $[-1,1]$. This concentration property
makes truncated PSWFs useful as compactly supported mollifiers and particle-mesh
window functions, and is the reason they reduce the number of Fourier modes compared
with Gaussian choices at the same tolerance~\cite{jiangDualspaceMultilevelKernelsplitting2025,afklintebergFastSummationStokes2026,bostromFastEwaldSummation2026}.

With the Fourier-transform convention \eqref{eq:Fourier_integrals}, the
integral formulation \eqref{eq:PSWF_integral}, together with the evenness of
$\psi_0^c$, gives
\begin{align}
\widehat{\psi_0^c\,\mathbf{1}_{[-1,1]}}(k)
&=
\lambda_0\psi_0^c(k/c),
\qquad k\in\mathbb R.
\end{align}
Here $\mathbf{1}_I$ denotes the indicator function of the set $I$. Thus,
truncating a PSWF in one space gives a simple smooth expression in the
Fourier-dual space.

The PSWFs are not available in elementary closed form, but can be computed efficiently from the singular Sturm--Liouville
problem~\cite{osipovProlateSpheroidalWave2013,osipovEvaluationProlateSpheroidal2014}
\begin{align}
(1-x^2)(\psi_j^c)''
-2x(\psi_j^c)'
+
(\chi_j-c^2x^2)\psi_j^c
&=
0,
\qquad x\in[-1,1],
\end{align}
where $\chi_j$ is the corresponding Sturm--Liouville eigenvalue. In practice, $\psi_j^c$ is expanded in Legendre polynomials, with coefficients obtained from a tridiagonal eigenvalue problem\cite{osipovEvaluationProlateSpheroidal2014}. For fixed values of $c$, the required PSWF data and associated eigenvalues can be precomputed and tabulated.

The eigenvalue $\lambda_0$ can, for example, be obtained from \eqref{eq:PSWF_integral} at $x=0$. Differentiating \eqref{eq:PSWF_integral} gives
\begin{align}
(\psi_j^c)'(x)
&=
\frac{\i c}{\lambda_j}
\int_{-1}^{1}t\,\psi_j^c(t)e^{\i cxt}\,\d t,
\label{eq:PSWF_firstderivative}
\\
(\psi_j^c)''(x)
&=
-\frac{c^2}{\lambda_j}
\int_{-1}^{1}t^2\,\psi_j^c(t)e^{\i cxt}\,\d t.
\label{eq:PSWF_secondderivative}
\end{align}
The derivatives can likewise be precomputed and tabulated.

\section{The Brinkmanlet and its representation}
\label{sec:Brinkmanlet}

The \emph{Brinkmanlet} is the fundamental solution associated with the
point-force distribution $\bm f(\bx)=\bm\rho\,\delta(\bx-\bx_0)$, where $\bm\rho$ is the force strength and
$\bx_0$ is the force location. Moreover, taking the divergence of the momentum equation in
\eqref{eq:Brinkman_equations} and using the incompressibility condition gives
\begin{align}
\Delta p(\bx)
=
\nabla \cdot \bigl(\bm\rho\,\delta(\bx-\bx_0)\bigr).
\end{align}
The pressure is therefore
\begin{align}
p(\bx)
=
-\bm\rho\cdot \nabla L_0(\bx-\bx_0),
\end{align}
where $L_0$ denotes the Laplace kernel satisfying
$-\Delta L_0(\bx)=\delta(\bx)$; that is, $L_0(r)=-\log r/(2\pi)$ in two dimensions
and $L_0(r)=1/(4\pi r)$ in three dimensions. Substitution into the momentum equation gives
\begin{align}\label{eq:momentum_L0}
(-\Delta+\lambda^2)\bu(\bx)
=
\bigl(\nabla\otimes\nabla-\mathbb I\Delta\bigr)
L_0(\bx-\bx_0)\,\bm\rho.
\end{align}
We then introduce the modified biharmonic kernel $B_\lambda$, defined by
\begin{align}\label{eq:modbiharmonic_equation}
\Delta(\Delta-\lambda^2)B_\lambda(\bx)=\delta(\bx).
\end{align}
Comparing \eqref{eq:modbiharmonic_equation} with the definition of $L_0$ gives $(-\Delta+\lambda^2)B_\lambda=L_0$, and inserting this into \eqref{eq:momentum_L0} yields
\begin{align}
\bu(\bx)
=
\bigl(\nabla\otimes\nabla-\mathbb I\Delta\bigr)
B_\lambda(\bx-\bx_0)\,\bm\rho.
\end{align}
The Brinkmanlet is therefore given by~\cite{cortezComputationThreedimensionalBrinkman2010,nguyenFastMethodCompute2016}
\begin{align}\label{eq:Brinkmanlet}
S_\lambda(\bx)
=
\bigl(\nabla\otimes\nabla-\mathbb I\Delta\bigr)
B_\lambda(\bx),
\end{align}
with Fourier transform
\begin{align}\label{eq:Brinkmanlet_hat}
\hat S_\lambda(\bk)
=
\bigl(k^2\mathbb I-\bk\otimes\bk\bigr)
\hat B_\lambda(\bk).
\end{align}

Taking the Fourier transform of \eqref{eq:modbiharmonic_equation} gives the explicit expression for the Fourier transform of the modified biharmonic kernel
\begin{align}\label{eq:hatBlambda}
    \hat B_\lambda(k)
    =
    \frac{1}{k^2(k^2+\lambda^2)}.
\end{align}
This expression is the same in two and three dimensions.
In real space, the modified biharmonic kernel is given by
\begin{align}\label{eq:modified_biharmonic_real_space}
    B_\lambda(r)
    =
    \begin{cases}
    -\dfrac{\log r+K_0(\lambda r)}{2\pi\lambda^2}, & d=2,\\[8pt]
    \dfrac{1-e^{-\lambda r}}{4\pi\lambda^2 r}, & d=3.
    \end{cases}
\end{align}

Inserting \eqref{eq:modified_biharmonic_real_space} into \eqref{eq:Brinkmanlet} and using \eqref{eq:raddiff2} and \eqref{eq:raddiff3} gives the explicit expressions for the Brinkmanlet, with $s:=\lambda r$ and $r>0$,
\begin{align}\label{eq:Brinkmanlet_explicit}
S_\lambda(\bx)
=
\begin{cases}
-\dfrac{1-s^2K_0(s)-sK_1(s)}{2\pi\lambda^2r^2}\,\mathbb I
+\dfrac{2-s^2K_0(s)-2sK_1(s)}{2\pi\lambda^2r^4}\,\bx\otimes\bx, & d=2,\\[10pt]
-\dfrac{1-(1+s+s^2)e^{-s}}{4\pi\lambda^2r^3}\,\mathbb I
+\dfrac{3-(3+3s+s^2)e^{-s}}{4\pi\lambda^2r^5}\,\bx\otimes\bx, & d=3.
\end{cases}
\end{align}

\begin{remark}
The same representation gives the Stokeslet when $B_\lambda$ is replaced by
the biharmonic kernel \(B_0\), satisfying
$\Delta^2 B_0(\bx) = \delta(\bx)$, given by $B_0(r)=r^2\log r/(8\pi)$ in two dimensions and $B_0(r)=-r/(8\pi)$ in three dimensions. In this case,
$S_0(\bx)=\bigl(\nabla\otimes\nabla-\mathbb I\Delta\bigr)B_0(\bx)$,
which is the standard biharmonic representation of the Stokeslet;
see, e.g.,~\cite{afklintebergFastSummationStokes2026}.
\end{remark}

\begin{remark}\label{rem:modified_biharmonic_stokes_limit}
In three dimensions, the modified biharmonic kernel $B_\lambda$ does not
converge directly to the biharmonic kernel $B_0$ as $\lambda\to0$.
Instead,
\begin{align}
B_\lambda(r)
=
\frac{1}{4\pi\lambda}
-\frac{r}{8\pi}
+ \O(\lambda).
\end{align}
The first term diverges, but it is independent of $r$ and
therefore vanishes under differentiation. The second term is $B_0(r)$.
The same holds in two dimensions, up to an additional quadratic term
with a $\lambda$-dependent coefficient.

\end{remark}

\subsection{Kernel splitting of the Brinkmanlet}
\label{sec:basic_split}

Let $\gamma_\sigma$ be a radial mollifier with smoothing length $\sigma>0$. Following the
biharmonic approach for the Stokeslet in~\cite{afklintebergFastSummationStokes2026},
we now define the splitting of the modified biharmonic kernel as
\begin{align}\label{eq:modbiharmonic_split}
B_\lambda(\bx)
=
M_{B_\lambda}^{\sigma}(\bx)
+
R_{B_\lambda}^{\sigma}(\bx),
\quad
M_{B_\lambda}^{\sigma}(\bx)
:=
(B_\lambda * \gamma_\sigma)(\bx),
\quad
R_{B_\lambda}^{\sigma}(\bx)
:=
B_\lambda(\bx)-M_{B_\lambda}^{\sigma}(\bx).
\end{align}
Since the modified biharmonic kernel is radial, the corresponding
Fourier-space splitting is
\begin{align}\label{eq:modbiharmonic_split_fourier}
\widehat B_\lambda(k)
=
\widehat M_{B_\lambda}^{\sigma}(k)
+
\widehat R_{B_\lambda}^{\sigma}(k),
\qquad
\widehat M_{B_\lambda}^{\sigma}(k)
=
\frac{\hat\gamma_\sigma(k)}
{k^2(k^2+\lambda^2)},
\qquad
\widehat R_{B_\lambda}^{\sigma}(k)
=
\frac{1-\hat\gamma_\sigma(k)}
{k^2(k^2+\lambda^2)}.
\end{align}
Applying $\nabla\otimes\nabla-\mathbb I\Delta$ to the terms in
\eqref{eq:modbiharmonic_split}, or equivalently multiplying the terms in
\eqref{eq:modbiharmonic_split_fourier} by $k^2\mathbb I-\bk\otimes\bk$,
gives the corresponding Brinkmanlet splittings
\begin{align}
S_\lambda &= M_{S_\lambda}^{\sigma} + R_{S_\lambda}^{\sigma},&
M_{S_\lambda}^{\sigma} &= \bigl(\nabla\otimes\nabla-\mathbb I\Delta\bigr)
M_{B_\lambda}^{\sigma},&
R_{S_\lambda}^{\sigma}
&=\bigl(\nabla\otimes\nabla-\mathbb I\Delta\bigr)
R_{B_\lambda}^{\sigma},
\label{eq:basic_split}\\
\widehat S_\lambda
&=\widehat M_{S_\lambda}^{\sigma} + \widehat R_{S_\lambda}^{\sigma},&
\widehat M_{S_\lambda}^{\sigma}&=\bigl(k^2\mathbb I-\bk\otimes\bk\bigr)
\widehat M_{B_\lambda}^{\sigma},
& \widehat R_{S_\lambda}^{\sigma}
&=\bigl(k^2\mathbb I-\bk\otimes\bk\bigr)
\widehat R_{B_\lambda}^{\sigma}.
\label{eq:basic_split_fourier}
\end{align}

As described in Section~\ref{sec:intro}, the fast summation methods evaluate the
mollified contribution in Fourier space and the residual kernel contribution
locally in physical space. The modified biharmonic Fourier-space kernels are radial,
and their real-space counterparts can be obtained numerically using
the inverse radial Hankel transform $\mathcal H_d^{-1}$.
The Brinkmanlet kernels then follow by applying $\nabla\otimes\nabla-\mathbb I\Delta$ to these radial functions in physical space. For the residual kernel, \eqref{eq:raddiff2} and \eqref{eq:raddiff3}
give
\begin{align}\label{eq:residual_tensor_decomposition}
R_{S_\lambda}^{\sigma}(\bx)
=
\bigl(R_{B_\lambda}^{\sigma}\bigr)_{\mathrm{diag}}(r)
\frac{\mathbb I}{r}
+
\bigl(R_{B_\lambda}^{\sigma}\bigr)_{\mathrm{offd}}(r)
\frac{\bx\otimes\bx}{r^3},
\qquad r=|\bx|,
\end{align}
where
\begin{align}
\bigl(R_{B_\lambda}^{\sigma}\bigr)_{\mathrm{diag}}
:=
-(d-2)\bigl(R_{B_\lambda}^{\sigma}\bigr)'-r\bigl(R_{B_\lambda}^{\sigma}\bigr)'',
\qquad
\bigl(R_{B_\lambda}^{\sigma}\bigr)_{\mathrm{offd}}
:=
r\bigl(R_{B_\lambda}^{\sigma}\bigr)''-\bigl(R_{B_\lambda}^{\sigma}\bigr)'.
\end{align}

\subsection{Multilevel kernel splitting}
\label{sec:multilevel_brinkman_split}

Multilevel kernel splitting is the basis of multilevel summation methods\cite{brandtMultilevelMatrixMultiplication1990,skeelMultipleGridMethods2002,hardyMultilevelSummationElectrostatic2009}.
The DMK framework~\cite{jiangDualspaceMultilevelKernelsplitting2025} replaces the
single-level splitting \eqref{eq:basic_split} by a multilevel hierarchy of
scale-dependent kernel splittings coupled to an adaptive tree.
The tree is obtained by recursively subdividing the unit box $\Omega$, which forms
level $0$, into $2^d$ child boxes, until each box that is not subdivided, called a
leaf box, contains at most a prescribed number of points. Boxes at level $\ell$ have side length $r_\ell=2^{-\ell}$, and
the finest level is $\ell=L$. For a sequence of
level-dependent smoothing lengths $\sigma_\ell$, we define
\begin{align}
M_\ell
&:=
M_{S_\lambda}^{\sigma_\ell},
\qquad
R_\ell
:=
R_{S_\lambda}^{\sigma_\ell}.
\end{align}
The associated \emph{difference kernels} are defined by
\begin{align}\label{eq:difference_kernels}
D_\ell
&:=
M_{\ell+1}-M_\ell
{}=R_\ell-R_{\ell+1},
\qquad
\widehat D_\ell
=
\widehat M_{\ell+1}-\widehat M_\ell.
\end{align}
The Brinkmanlet can now be written as the \emph{telescoping splitting}
\begin{align}
S_\lambda
=
M_0
+
\sum_{\ell=0}^{L-1} D_\ell
+
R_L,
\label{eq:telescoping_split}
\end{align}
which follows since $M_0+\sum_{\ell=0}^{L-1}D_\ell=M_L$ and $M_L+R_L=S_\lambda$ by
\eqref{eq:basic_split}. Each term in \eqref{eq:telescoping_split} is evaluated
according to its localization. The mollified kernel $M_0$ is smooth and long-ranged
and is evaluated in Fourier space on the root box ($\ell=0$). Each residual kernel $R_\ell$ is
singular at the origin but vanishes, or is negligible to the prescribed tolerance,
beyond a distance proportional to $r_\ell$. By \eqref{eq:difference_kernels}, the
difference kernel $D_\ell$ has the same localization and couples only neighboring
boxes at level $\ell$. Since $D_\ell$ is the difference of two mollified kernels, it
is also smooth, and $\widehat D_\ell$ is negligible beyond a wavenumber proportional to
$1/r_\ell$. Each $D_\ell$ is therefore localized in both physical and Fourier space
and is evaluated with a local Fourier representation at level $\ell$. Finally, $R_L$
is evaluated directly in physical space. The resulting
algorithm is described in Section~\ref{sec:dmk_parameter_selection}.

\section{Modified biharmonic mollifiers}
\label{sec:modified_biharmonic_mollifiers}

The mollifier $\gamma_{\sigma}$ enters only through the modified biharmonic splitting
\eqref{eq:modbiharmonic_split}, from which the Brinkmanlet splitting
\eqref{eq:basic_split} follows by differentiation. It determines the localization
of both the mollified and residual kernels. For fast summation, we want the residual
kernel to be localized in physical space for direct evaluation, and the mollified
kernel to be localized in Fourier space for efficient Fourier evaluation. These are competing goals:
strong localization in physical space generally requires a larger Fourier
bandwidth, and vice versa~\cite{slepianCommentsFourierAnalysis1983}.

We introduce a mollifier tailored to the modified biharmonic kernel
splitting. The conditions are chosen so that the singularities at $k=0$ and $k=\pm\i\lambda$, associated with
the factors $1/k^2$ and $1/(k^2+\lambda^2)$ in
$\widehat{R}_{B_{\lambda}}^{\sigma}$, become removable, which is the key property used to
obtain localization in physical space.

\begin{definition}\label{def:mbmollifier}
Let $\lambda>0$ and $d\in\{2,3\}$. A radial function with Fourier transform $\widehat\gamma_\sigma(k)$, depending on the smoothing length $\sigma>0$,
is called a \emph{modified biharmonic mollifier} if it is polynomially
bounded for real $k$, admits an even entire extension in the radial Fourier
variable $k\in\mathbb C$, and satisfies
\begin{enumerate}
\item[(i)] $\widehat\gamma_\sigma(k)\to1$ as $\sigma\to0$ for
$k\in[0,\infty)$,
\item[(ii)] $\widehat\gamma_\sigma(0)=1$ for all $\sigma>0$,
\item[(iii)] $\widehat\gamma_\sigma(\i\lambda)=1$ for all $\sigma>0$.
\end{enumerate}
We call a function that has the same properties but satisfies only (i)--(ii) a
\emph{Laplace mollifier}, denoted by $\widehat\phi_\sigma(k)$. %
\end{definition}

Condition (i) ensures that $\widehat M_G^\sigma=\widehat G\widehat\gamma_\sigma\to\widehat G$
pointwise as $\sigma\to0$ for a kernel $G$, and condition (ii) normalizes the mollifier.
Conditions (ii)--(iii) give the following factorization.

\begin{lemma}\label{lem:mb_factorization}
Let $\widehat\gamma_\sigma$ be a modified biharmonic mollifier. Then there exists an
even entire function $q_\sigma$ such that
\begin{align}
1-\widehat\gamma_\sigma(k)
=
k^2(k^2+\lambda^2)\,q_\sigma(k).
\end{align}
Hence,
$\widehat R_{B_\lambda}^{\sigma}(k)=q_\sigma(k)$.
\end{lemma}

\begin{proof}
By Definition~\ref{def:mbmollifier}, $\widehat\gamma_\sigma$ admits an even
entire extension in the radial Fourier variable. Hence its Taylor expansion
at $k=0$ contains only even powers. Condition (ii) implies that
$1-\widehat\gamma_\sigma(k)$ vanishes at $k=0$, and by evenness the zero is
of at least second order. Thus, $k^2$ is a factor of
$1-\widehat\gamma_\sigma(k)$.

Condition (iii) implies that $1-\widehat\gamma_\sigma(k)$ vanishes at
$k=\i\lambda$, and by evenness also at $k=-\i\lambda$. Hence,
$k^2+\lambda^2$ is also a factor. The quotient therefore extends to an entire
function $q_\sigma$. Since both the numerator and the polynomial
$k^2(k^2+\lambda^2)$ are even, $q_\sigma$ is even.
\end{proof}

By Lemma~\ref{lem:mb_factorization}, the regularity and decay of
$R_{B_\lambda}^{\sigma}$ are controlled by the analytic and localization
properties of $\widehat\gamma_\sigma$. Combined with the Paley--Wiener theorem, the
lemma gives the key real-space localization property of the splitting. For compactly
supported modified biharmonic mollifiers, the residual kernel is supported in the same
ball as the mollifier.

\begin{proposition}\label{prop:residual_support}
Let $\gamma_\sigma$ be a modified biharmonic mollifier compactly supported in
the closed ball $B_{r_c}(0)$. Then the residual kernel
$R_{S_\lambda}^{\sigma}$ is also compactly supported in $B_{r_c}(0)$.
\end{proposition}

\begin{proof}
We first consider the residual kernel
$R_{B_\lambda}^{\sigma}$. Since $\gamma_\sigma$ is supported in
$B_{r_c}(0)$, the Paley--Wiener theorem for radial Fourier transforms
implies that $\widehat\gamma_\sigma$ extends to an even entire function
satisfying the bound \eqref{eq:radial_paley_wiener_bound}.

By Lemma~\ref{lem:mb_factorization}, we have
$1-\widehat\gamma_\sigma(z)
=
z^2(z^2+\lambda^2)q_\sigma(z)$,
where $q_\sigma$ is even and entire. Division by the polynomial
$z^2(z^2+\lambda^2)$ does not increase the exponential type or introduce
more than polynomial growth. Thus $q_\sigma$, which equals
$\widehat R_{B_\lambda}^{\sigma}$ on the real axis, satisfies the same type
of Paley--Wiener bound as in \eqref{eq:radial_paley_wiener_bound}. The theorem therefore gives
$\operatorname{supp} R_{B_\lambda}^{\sigma}\subseteq B_{r_c}(0)$.

Finally, since
$R_{S_\lambda}^{\sigma}(\bx)
=
(\nabla\otimes\nabla-\mathbb I\Delta)
R_{B_\lambda}^{\sigma}(\bx)$,
and differentiation does not enlarge support, $\operatorname{supp} R_{S_\lambda}^{\sigma}
\subseteq
\operatorname{supp} R_{B_\lambda}^{\sigma}
\subseteq
B_{r_c}(0)$.
\end{proof}

\subsection{An appropriate mollifier construction}
\label{sec:mb_mollifier_construction}

Given a Laplace mollifier $\widehat\phi_\sigma$ with $\widehat\phi_\sigma(\i\lambda)\neq0$ and $\widehat\phi_\sigma(\i\lambda)\to1$ as $\sigma\to0$,
a modified biharmonic
mollifier can be constructed by multiplying $\widehat\phi_\sigma$ by a
quadratic correction factor $1+\zeta k^2$ in Fourier space and choosing
$\zeta$ to satisfy condition (iii) of Definition~\ref{def:mbmollifier}. This gives
\begin{align}\label{eq:general_mollifier}
\widehat\gamma_\sigma(k)
=
\widehat\phi_\sigma(k)
\left(
1+\zeta k^2
\right),
\qquad
\zeta
=
\frac{1-\widehat\phi_\sigma(\i\lambda)^{-1}}{\lambda^2}.
\end{align}
Conditions (i) and (ii) are preserved by this correction. Indeed, $\widehat\gamma_\sigma(0)=\widehat\phi_\sigma(0)=1$, and $\zeta\to0$ as $\sigma\to0$, so $\widehat\gamma_\sigma(k)\to1$ for fixed $k$. Condition (iii) holds by the choice of $\zeta$.
The factor $k^2$ is the lowest-order polynomial correction that preserves evenness.

The construction \eqref{eq:general_mollifier} is closely related to the Hasimoto-type
functions used in Ewald summation for Stokes flow when the Laplace mollifier is chosen to be Gaussian~\cite{hasimotoPeriodicFundamentalSolutions1959,
fioreFastStokesianDynamics2019}. In the Stokes limit $\lambda\to0$, assuming that
$\widehat\phi_\sigma$ is even and analytic, we have
$\widehat\phi_\sigma(\i\lambda)=1-\frac12\widehat\phi_\sigma''(0)\lambda^2+\mathcal O(\lambda^4)$, and therefore
\begin{align}
\lim_{\lambda\to 0}
\widehat\gamma_\sigma(k)
=
\widehat\phi_\sigma(k)
\left(
1-\frac12\widehat\phi_\sigma''(0)k^2
\right).
\end{align}
This corresponds to one of the proposed Stokes mollifiers in~\cite{afklintebergFastSummationStokes2026}. In the opposite limit $\lambda\to\infty$, provided
$\widehat\phi_\sigma(\i\lambda)^{-1}$ remains bounded, we have $\zeta\to0$ and hence
\begin{align}
\lim_{\lambda\to \infty}\widehat\gamma_\sigma(k)
=
\widehat\phi_\sigma(k).
\end{align}
Thus, the modified biharmonic mollifier reduces, to leading order, to a Laplace-type mollifier in the large-$\lambda$ limit. Moreover, since $\widehat B_{\lambda}(k)\sim 1/(\lambda^2 k^2)$, the modified biharmonic kernel approaches a scaled Laplace kernel in Fourier space.

\begin{remark}
Alternatives to \eqref{eq:general_mollifier} are also possible. One approach that follows the idea of a mollifier for the Yukawa kernel $\widehat L_\lambda(k)=1/(k^2+\lambda^2)$ in \cite{jiangDualspaceMultilevelKernelsplitting2025} is to define the mollified modified biharmonic kernel directly by
\begin{align}
\widehat M_{B_\lambda}^{\sigma}(k)
=
\frac{1}{\lambda^2}
\left(
\frac{\widehat\phi_\sigma(k)}{k^2}
-
\frac{\widehat\phi_\sigma(\sqrt{k^2+\lambda^2})}{k^2+\lambda^2}
\right),
\end{align}
which corresponds to the mollifier
\begin{align}
\widehat\gamma_\sigma(k)
=
\widehat\phi_{\sigma}(k)
+
\frac{k^2}{\lambda^2}
\left(
\widehat\phi_{\sigma}(k)
-
\widehat\phi_{\sigma}(\sqrt{k^2+\lambda^2})
\right).
\end{align}
Since $\widehat\phi_\sigma$ is even and entire, its composition with
$\sqrt{k^2+\lambda^2}$ is well defined and entire. This construction satisfies conditions (i)--(iii) of Definition~\ref{def:mbmollifier} and coincides with the ansatz \eqref{eq:general_mollifier} for the Gaussian splitting (see Section~\ref{sec:gaussian_split}). In the Stokes limit, it approaches
$\widehat\gamma_\sigma(k)$$=\widehat\phi_{\sigma}(k)-\frac{1}{2}k\widehat\phi'_{\sigma}(k)$. However, this form of the mollifier is numerically problematic for small $\lambda$ due to cancellation.

Another possibility is to use a correction that is only first order in the
polynomial factor:
\begin{align}\label{eq:general_mollifier_diff}
\widehat\gamma_\sigma(k)
=
\widehat\phi_{\sigma}(k)
+
\zeta\, k \widehat\phi_{\sigma}'(k),
\qquad
\zeta
=
\frac{1-\widehat\phi_\sigma(\i\lambda)}
{\i\lambda\widehat\phi_{\sigma}'(\i\lambda)}.
\end{align}
This formula requires $\widehat\phi_\sigma'(\i\lambda)\neq0$.
If $\widehat\phi_\sigma''(0)\neq0$, then $\zeta\to -1/2$ as
$\lambda\to0$, yielding
$\widehat\gamma_\sigma(k)$$
=
\widehat\phi_{\sigma}(k)
-
\frac{1}{2}k\widehat\phi'_{\sigma}(k)$
in the Stokes limit. In our tests, however, we did not find any improvement
from using \eqref{eq:general_mollifier_diff} instead of
\eqref{eq:general_mollifier}. We found that the coefficient $\zeta$ in
\eqref{eq:general_mollifier} was less sensitive to roundoff for small $\lambda$ and easier to evaluate reliably than its counterpart in \eqref{eq:general_mollifier_diff}.
\end{remark}

\section{The windowed kernel and free-space correction}
\label{sec:windowed_kernel}

Both DMK and fast Ewald summation evaluate the mollified far-field contribution
in Fourier space. We write it for the root-level kernel $M_0$ of the multilevel
splitting \eqref{eq:telescoping_split}. For fast Ewald summation, the same applies with
$M_0=M_{S_\lambda}^{\sigma}$ and $\sigma_0=\sigma$. In free space, this contribution is
\begin{align}
\bu_0^{\mathrm{far}}(\bx)
=
\sum_{j=1}^N M_0(\bx-\by_j)\bm\rho_j
=
\frac{1}{(2\pi)^d}
\int_{\mathbb R^d}
\widehat M_0(\bk)\widehat{\bm\rho}(\bk)
e^{\i\bk\cdot\bx}\,\d\bk,
\qquad
\widehat{\bm\rho}(\bk)
=
\sum_{j=1}^N \bm\rho_j e^{-\i\bk\cdot\by_j}.
\label{eq:fourier_integral}
\end{align}
The integral involves the Fourier transform of the modified biharmonic kernel
\eqref{eq:hatBlambda}, which is singular at $k=0$ and is therefore not directly
suitable for accurate discretization by numerical quadrature. To obtain a smooth,
nonsingular integrand, we replace the far-field kernel by a windowed kernel,
following the free-space convolution method of Vico
et al.~\cite{vicoFastConvolutionFreespace2016}, which has also been used for free-space
Ewald summation \cite{afklintebergFastEwaldSummation2017,baggeFastEwaldSummation2023} and in the DMK
framework~\cite{jiangDualspaceMultilevelKernelsplitting2025,afklintebergFastSummationStokes2026}.

All source--target separation vectors in $\Omega$ lie in a ball
of radius $\sqrt d$. As in the Stokes case~\cite{afklintebergFastSummationStokes2026},
we truncate at $\truncrad=r_0+\sqrt d$, where $r_0=1$ is the root-level mollification
radius in DMK. For fast Ewald summation, $r_0$ is replaced by the residual kernel
cutoff $r_c$. The truncation is applied to $B_\lambda$ before the convolution with
$\gamma_{\sigma_0}$, so the windowed kernel at $\bx$ depends on $B_\lambda$ in a ball of
radius $r_0$ around $\bx$. The additional $r_0$ ensures that $B_\lambda^{\truncrad}=B_\lambda$
in this ball for all $|\bx|\leq\sqrt d$, so that $W_0=M_0$ for all source--target
separations. 

We define
\begin{align}
B_\lambda^{\truncrad}(r)
:=
B_\lambda(r)\mathbf{1}_{[0,\truncrad]}(r),
\qquad
W_0(\bx)
:=
(\nabla\otimes\nabla-\mathbb I\Delta)
(B_\lambda^{\truncrad}\ast\gamma_{\sigma_0})(\bx),
\end{align}
with Fourier transform
\begin{align}
\widehat W_0(\bk)
=
(k^2\mathbb I-\bk\otimes\bk)\,
\widehat B_\lambda^{\truncrad}(\bk)\,
\widehat\gamma_{\sigma_0}(\bk),
\qquad k=|\bk|.
\label{eq:windowed_root_symbol}
\end{align}
For a compactly supported mollifier this preserves the physical interactions in the
domain, while for a Gaussian it introduces an error from the omitted tail.

However, the Fourier decay of a function is limited by its smoothness, and
$B_\lambda^{\truncrad}$ is discontinuous at $r=\truncrad$. In three dimensions,
$\widehat B_\lambda(k)=\O(k^{-4})$, whereas the jump in $B_\lambda^{\truncrad}$
gives an oscillatory term proportional to
$B_\lambda(\truncrad)\cos(k\truncrad)k^{-2}$. Even if the kernel is made
continuous at the cutoff, the jump in its first derivative gives a term
proportional to $B_\lambda'(\truncrad)\sin(k\truncrad)k^{-3}$.
For the Stokeslet, Bagge and Tornberg~\cite{baggeFastEwaldSummation2023} proposed
adding a polynomial $a+br^2$ to the biharmonic kernel $B_0$ before truncation.
Since this polynomial is mapped by $\nabla\otimes\nabla-\mathbb I\Delta$ to a
constant tensor, its effect can be compensated explicitly. The coefficients can be
chosen so that the truncated kernel is continuously differentiable at the cutoff,
which removes both of these terms. The following lemma gives the corresponding
correction for the modified biharmonic kernel, which reduces to the biharmonic
expression of Bagge and Tornberg in the Stokes limit $\lambda\to0$.

\begin{lemma}\label{lem:Corr}
Let $d\in\{2,3\}$, and define
\begin{align}\label{eq:Bcorr}
B^{\mathrm{corr}}_{\lambda}(r)
:=
\bigl(B_{\lambda}(r)+a+br^2\bigr)
\mathbf{1}_{[0,\tilde C]}(r),
\end{align}
where
\begin{align}\label{eq:Bcorr_coeffs}
b
=
-\frac{B_{\lambda}'(\tilde C)}{2\tilde C},
\qquad
a
=
-B_{\lambda}(\tilde C)-b\tilde C^2.
\end{align}
Then, as $k\to\infty$,
\begin{align}
\widehat B^{\mathrm{corr}}_{\lambda}(k)
=
\begin{cases}
\mathcal O(k^{-7/2}), & d=2,\\
\mathcal O(k^{-4}), & d=3.
\end{cases}
\end{align}
Furthermore, for $0<r<\tilde C$,
\begin{align}\label{eq:corrected_brinkmanlet}
S_{\lambda}(\bx)
=
(\nabla\otimes\nabla - \mathbb I\Delta)\,
B^{\mathrm{corr}}_{\lambda}(\bx)
+
2(d-1)b\,\mathbb I,
\qquad r=|\bx|.
\end{align}
\end{lemma}

\begin{proof}
Let $F(r):=B_\lambda(r)+a+br^2$. By the definitions of $a$ and $b$ we have $F(\tilde C)=F'(\tilde C)=0$.

We first prove the Fourier decay for $d=3$. Set $H(r):=rF(r)$. By \eqref{eq:radFT}, the Fourier transform of $B^{\mathrm{corr}}_{\lambda}$ is
\begin{align}
\widehat B_{\lambda}^{\mathrm{corr}}(k)
&=
4\pi\int_0^{\tilde C}
F(r)\frac{\sin(kr)}{kr}\,r^2\,\d r
=
\frac{4\pi}{k}
\int_0^{\tilde C}H(r)\sin(kr)\,\d r.
\end{align}
In three dimensions, $H(r)=(1-e^{-\lambda r})/(4\pi\lambda^2)+ar+br^3$, which is
smooth on $[0,\tilde C]$ and satisfies $H(0)=0$. Integrating by parts twice gives
\begin{align}
\widehat B_{\lambda}^{\mathrm{corr}}(k)
=
-\frac{4\pi}{k^2}\tilde C F(\tilde C)\cos(k\tilde C)
+
\frac{4\pi}{k^3}
\bigl(F(\tilde C)+\tilde C F'(\tilde C)\bigr)\sin(k\tilde C)
-\frac{4\pi}{k^3}
\int_0^{\tilde C}H''(r)\sin(kr)\,\d r.
\end{align}
The boundary terms vanish since $F(\tilde C)=F'(\tilde C)=0$.
One further integration by parts gives
\begin{align}
\int_0^{\tilde C}H''(r)\sin(kr)\,\d r
=
\frac{
-H''(\tilde C)\cos(k\tilde C)+H''(0)
}{k}
+
\frac{1}{k}
\int_0^{\tilde C}H'''(r)\cos(kr)\,\d r =
\mathcal O(k^{-1}).
\end{align}
The remaining integral is uniformly bounded in $k$ since $H'''$ is bounded on
$[0,\tilde C]$. Therefore,
$\widehat B_{\lambda}^{\mathrm{corr}}(k)=\mathcal O(k^{-4})$
as $k\to\infty$.

For $d=2$, we split $F$ with a smooth cutoff into a part near the origin and a part
away from it. The first part contributes $\mathcal O(k^{-4})$. For the second part,
the leading boundary terms from integration by parts vanish because the corrected
kernel is continuously differentiable at $r=\tilde C$, and the decay of the Bessel
functions limits the remainder to $\mathcal O(k^{-7/2})$. The details are given in
Appendix~\ref{sec:corr_decay_2d}.

Finally, for $0<r<\tilde C$,
$B_{\lambda}^{\mathrm{corr}}(r)=B_\lambda(r)+a+br^2$.
The derivatives of the constant term vanish, while
$(\nabla\otimes\nabla-\mathbb I\Delta)|\bx|^2 = -2(d-1)\mathbb I$.
Together with \eqref{eq:Brinkmanlet}, this gives \eqref{eq:corrected_brinkmanlet}.
\end{proof}

In three dimensions, the coefficients
\eqref{eq:Bcorr_coeffs} reduce to
\begin{align}\label{eq:corr_coefficients_3d}
a =
\frac{(\lambda\tilde C+3)e^{-\lambda\tilde C}-3}
{8\pi\lambda^2\tilde C}
\qquad\text{and}\qquad
b
=
\frac{1-(1+\lambda\tilde C)e^{-\lambda\tilde C}}
{8\pi\lambda^2\tilde C^3},
\end{align}
and the Fourier transform is
\begin{align}\label{eq:Bhatcorr}
\begin{split}
\widehat B_{\lambda}^{\mathrm{corr}}(k)
=
\frac{k-e^{-\lambda\tilde C}
\bigl(\lambda\sin(k\tilde C)+k\cos(k\tilde C)\bigr)}
{k^3(k^2+\lambda^2)}
+
24\pi b\,
\frac{k\tilde C\cos(k\tilde C)-\sin(k\tilde C)}{k^5}.
\end{split}
\end{align}
Small-$\lambda$ expansions of $B_\lambda$, $a$, and $b$ are given in
Appendix~\ref{sec:small_lambda_expansions}.
In two dimensions, $\widehat B_{\lambda}^{\mathrm{corr}}$ can be evaluated by
applying standard quadrature to the radial transform \eqref{eq:radFT}.

The corrected windowed Fourier transform $\widehat W_0^{\mathrm{corr}}$ is obtained
from \eqref{eq:windowed_root_symbol} by replacing $\widehat B_{\lambda}^{\truncrad}$
with $\widehat B_{\lambda}^{\mathrm{corr}}$. By Lemma~\ref{lem:Corr}, the corrected
kernel differs from the Brinkmanlet by the constant tensor $2(d-1)b\,\mathbb I$ for
$0<r<\tilde C$. Convolution with the normalized mollifier preserves this constant,
up to the omitted tail for a mollifier that is not compactly supported. The contribution of $M_0$ is
therefore recovered by
\begin{align}\label{eq:windowed_far_field}
\bu_0^{\mathrm{far}}(\bx)
\approx
\sum_{j=1}^N
W_0^{\mathrm{corr}}(\bx-\by_j)\bm\rho_j
+
2(d-1)b
\sum_{j=1}^N
\bm\rho_j.
\end{align}

\begin{remark}\label{rem:corr}
Recall from Remark~\ref{rem:modified_biharmonic_stokes_limit} that, in three dimensions, $B_\lambda$ approaches the biharmonic kernel $-r/(8\pi)$ only up to an unbounded additive constant, namely $1/(4\pi\lambda)$. The corrected truncation removes this ambiguity, since the divergent constant is absorbed into the correction coefficient $a$. In fact,
\begin{align}\label{eq:corr_limit}
\lim_{\lambda\to0}
B_\lambda^{\mathrm{corr}}(r)
=
-\frac{1}{8\pi}
\left(
r-\frac{\tilde C}{2}
-\frac{r^2}{2\tilde C}
\right)
\mathbf{1}_{[0,\tilde C]}(r),
\end{align}
which is precisely the corrected truncated biharmonic kernel used in the Stokes case \cite{afklintebergFastSummationStokes2026}.
Thus, the corrected truncated kernel both improves the Fourier decay and gives the correct Stokes limit of the Brinkman splitting.
\end{remark}
\begin{remark}\label{rem:direct_truncation}
The Brinkmanlet can also be truncated directly, using
$\bigl(S_\lambda\mathbf{1}_{[0,\tilde C]}\bigr)*\gamma_{\sigma_0}$ as the windowed kernel.
No derivatives are then applied after the truncation, so no correction is needed. Since
$B_\lambda^{\mathrm{corr}}$ is continuously differentiable at $r=\tilde C$,
\eqref{eq:corrected_brinkmanlet} gives
$(\nabla\otimes\nabla-\mathbb I\Delta)B_\lambda^{\mathrm{corr}}
=\bigl(S_\lambda-2(d-1)b\,\mathbb I\bigr)\mathbf{1}_{[0,\tilde C]}$ without boundary
terms. For a compactly supported mollifier, the two constructions therefore give the
same result in \eqref{eq:windowed_far_field}. We nevertheless truncate the modified
biharmonic kernel, for two reasons. First, the windowed kernel then has the same
structure as all other terms in \eqref{eq:telescoping_split}, namely
$\nabla\otimes\nabla-\mathbb I\Delta$ applied to a scalar radial kernel. In Fourier
space, every term is therefore the same tensor factor $k^2\mathbb I-\bk\otimes\bk$
times a scalar radial function, and only this scalar function needs to be precomputed
and stored. Second, in three dimensions this scalar function is given in closed form by
\eqref{eq:Bhatcorr}, whereas direct truncation requires the Fourier transforms of two
radial functions, each with a jump at $r=\tilde C$.
\end{remark}

\section{Kernel estimates and truncation errors}
\label{sec:truncation_error_estimates}

The mollified, windowed, and difference kernels are evaluated in Fourier space.
The number of Fourier modes needed for a given tolerance, and hence the cost of the
method, is set by how fast their Fourier transforms decay. In this section, we
show that this decay is governed by the mollifier, and that increasing $\lambda$ does
not slow it. Apart from its appearance in the mollifier, the Brinkman parameter enters
the mollified and difference kernels only through the factor $(k^2+\lambda^2)^{-1}\le
k^{-2}$, and the three-dimensional bound for the corrected windowed kernel in Proposition~\ref{prop:windowed_fourier_bounds} is independent of $\lambda$ and $\tilde C$, so the parameters need not be adapted to $\lambda$.

Consider a generic Fourier-evaluated tensor kernel $K$ arising in the Brinkmanlet splitting, for example $M_0$, $D_\ell$, or $W_0^{\mathrm{corr}}$. Its contribution $\bu_K$ to the potential has the form \eqref{eq:fourier_integral}, with $K$ in place of $M_0$.
Let $\bu_{K,\Omega_K}$ denote the contribution obtained by truncating the Fourier
integral to a bounded region $\Omega_K$ around the origin. For a force density $\bm f\in L^2(\R^d)$, with $\widehat{\bm f}$ in place of $\widehat{\bm\rho}$ in \eqref{eq:fourier_integral}, Parseval's identity gives
\begin{align}\label{eq:fourier_truncation_bound}
\|\bu_K-\bu_{K,\Omega_K}\|_{L^2}
\le
\sup_{\bk\notin\Omega_K}\|\widehat K(\bk)\|_F\,
\|\bm f\|_{L^2},
\end{align}
where $\|\bm f\|_{L^2}=(\int_{\R^d}|\bm f(\bx)|^2\,\d\bx)^{1/2}$ and $\|A\|_F=(\sum_{i,j}|A_{ij}|^2)^{1/2}$ are the $L^2$ and Frobenius norms. The $L^2(\Omega)$ norms of the error and of $\bm f$, divided by $\sqrt{V}$, where $V$ is the volume of $\Omega$, are approximated by their root-mean-square values over a large number of uniformly distributed points in $\Omega$\cite{bostromFastEwaldSummation2026}. The same estimates hold for Fourier series. The bound \eqref{eq:fourier_truncation_bound} concerns only the truncation of the
Fourier integral; the discretization error of the truncated integral is negligible
for the grid spacings used in DMK\cite{jiangDualspaceMultilevelKernelsplitting2025}. The residual kernel,
which is evaluated in physical space, is compactly supported for a compactly supported
mollifier by Proposition~\ref{prop:residual_support}, while for a Gaussian we bound its
tail in three dimensions in Section~\ref{sec:gaussian_split}.

\begin{proposition}\label{prop:brinkmanlet_fourier_bound}
Let $\widehat\gamma_\sigma$ be a modified biharmonic mollifier. Then, for $k=|\bk|>0$,
\begin{align}\label{eq:brinkmanlet_fourier_bound}
\left\|\widehat M_{S_\lambda}^\sigma(\bk)\right\|_F
=
\sqrt{d-1}\,
\frac{|\widehat\gamma_\sigma(k)|}{k^2+\lambda^2}.
\end{align}
\end{proposition}

\begin{proof}
The Fourier transform of the mollified Brinkmanlet kernel is
\begin{align}
\widehat M_{S_\lambda}^\sigma(\bk)
=
\bigl(k^2\mathbb I-\bk\otimes\bk\bigr)
\frac{\widehat\gamma_\sigma(k)}{k^2(k^2+\lambda^2)}.
\end{align}
The matrix $k^2\mathbb I-\bk\otimes\bk$ has eigenvalue $0$ in the direction of $\bk$ and eigenvalue $k^2$ with multiplicity $d-1$ in the orthogonal directions, so its Frobenius norm is $\sqrt{d-1}\,k^2$. The identity \eqref{eq:brinkmanlet_fourier_bound} follows immediately.
\end{proof}

For the windowed kernel $W_0$, we state explicit bounds in three dimensions, with
and without the correction in Lemma~\ref{lem:Corr}.

\begin{proposition}\label{prop:windowed_fourier_bounds}
Assume $d=3$, and let $\widehat\gamma_{\sigma_0}$ be a modified biharmonic mollifier. Let
$\widehat W_0$ be given by \eqref{eq:windowed_root_symbol}, and let
$\widehat W_0^{\mathrm{corr}}$ denote the Fourier transform of the corrected
windowed kernel obtained by replacing
$\widehat B_{\lambda}^{\truncrad}$ with
$\widehat B_{\lambda}^{\mathrm{corr}}$. Then, for $k=|\bk|>0$,
\begin{align}\label{eq:W0_fourier_bound}
\|\widehat W_0(\bk)\|_F
&\le
2\sqrt{2}\,
\frac{\tilde C}{\lambda}\,
|\widehat\gamma_{\sigma_0}(k)|,
\end{align}
and
\begin{align}\label{eq:W0corr_fourier_bound}
\|\widehat W_0^{\mathrm{corr}}(\bk)\|_F
&\le
5\sqrt{2}\,
\frac{|\widehat\gamma_{\sigma_0}(k)|}{k^2}.
\end{align}
\end{proposition}

\begin{proof}
By \eqref{eq:windowed_root_symbol} and the eigenvalue argument used in
Proposition~\ref{prop:brinkmanlet_fourier_bound},
\begin{align}\label{eq:w0est}
\|\widehat W_0(\bk)\|_F
=
\sqrt{2}\,k^2
|\widehat B_{\lambda}^{\truncrad}(k)|
|\widehat\gamma_{\sigma_0}(k)|,
\qquad
\|\widehat W_0^{\mathrm{corr}}(\bk)\|_F
=
\sqrt{2}\,k^2
|\widehat B_{\lambda}^{\mathrm{corr}}(k)|
|\widehat\gamma_{\sigma_0}(k)|.
\end{align}
For the uncorrected kernel, set
$H_0(r):=rB_\lambda(r)=(1-e^{-\lambda r})/(4\pi\lambda^2)$, which is increasing
with $H_0(0)=0$. By \eqref{eq:radFT} and one integration by parts,
\begin{align}
\widehat B_{\lambda}^{\truncrad}(k)
=
\frac{4\pi}{k}\int_0^{\tilde C}H_0(r)\sin(kr)\,\d r
=
\frac{4\pi}{k^2}
\left(
-H_0(\tilde C)\cos(k\tilde C)
+\int_0^{\tilde C}H_0'(r)\cos(kr)\,\d r
\right).
\end{align}
Since $H_0'\ge0$, the integral is bounded by $H_0(\tilde C)$ in absolute value. Using
$1-e^{-x}\le x$ for $x\ge0$, we obtain
\begin{align}
|\widehat B_{\lambda}^{\truncrad}(k)|
\le
\frac{8\pi H_0(\tilde C)}{k^2}
=
\frac{2\bigl(1-e^{-\lambda\tilde C}\bigr)}{\lambda^2k^2}
\le
\frac{2\tilde C}{\lambda k^2},
\end{align}
and \eqref{eq:W0_fourier_bound} follows from \eqref{eq:w0est}.

For the corrected kernel, \eqref{eq:Bhatcorr} and
\eqref{eq:corr_coefficients_3d}, together with
$|\sin t|\le |t|$ and $|\cos t|\le1$, give
\begin{align}
|\widehat B_{\lambda}^{\mathrm{corr}}(k)|
\le
\frac{
1+e^{-\lambda\tilde C}(1+\lambda\tilde C)
+
48\pi |b|\tilde C
}{k^4}.
\end{align}
With $x=\lambda\tilde C$, \eqref{eq:corr_coefficients_3d} gives
$48\pi|b|\tilde C=6\bigl(1-e^{-x}(1+x)\bigr)/x^2$.
Since $0\le1-e^{-x}(1+x)\le x^2/2$ and
$e^{-x}(1+x)\le1$ for $x\ge0$, it follows that
$48\pi|b|\tilde C\le3$ and
$1+e^{-\lambda\tilde C}(1+\lambda\tilde C)\le2$. Hence,
\begin{align}
|\widehat B_{\lambda}^{\mathrm{corr}}(k)|
\le
\frac{5}{k^4},
\end{align}
and \eqref{eq:W0corr_fourier_bound} follows from \eqref{eq:w0est}.
\end{proof}
The explicit constants in Proposition~\ref{prop:windowed_fourier_bounds} rely on the closed-form transform \eqref{eq:Bhatcorr}. In two dimensions, where the transforms instead involve integrals of Bessel functions, integration by parts in the radial transform \eqref{eq:radFT} gives
$\widehat B_{\lambda}^{\truncrad}(k)=\mathcal O(k^{-3/2})$, while Lemma~\ref{lem:Corr} gives
$\widehat B_{\lambda}^{\mathrm{corr}}(k)=\mathcal O(k^{-7/2})$. The correction therefore
improves the decay in the same way as in three dimensions.

The difference kernels satisfy the same identity as the mollified kernel, with the
mollifier replaced by the difference of the mollifiers at two consecutive levels.

\begin{proposition}\label{prop:diff_fourier_bound}
Let $\gamma_{\sigma_\ell}$ and $\gamma_{\sigma_{\ell+1}}$ be the modified
biharmonic mollifiers defining the difference kernel $D_\ell$. Then, for $k=|\bk|>0$,
\begin{align}\label{eq:diff_fourier_bound}
\big\|\widehat D_{\ell}(\bk)\big\|_F
=
\sqrt{d-1}\,
\frac{
\left|
\widehat\gamma_{\sigma_{\ell+1}}(k)
-
\widehat\gamma_{\sigma_\ell}(k)
\right|
}
{k^2+\lambda^2}.
\end{align}
\end{proposition}

\begin{proof}
Using the definition of $\widehat D_\ell$ and
$\|k^2\mathbb I-\bk\otimes\bk\|_F=\sqrt{d-1}\,k^2$ gives
\eqref{eq:diff_fourier_bound}.
\end{proof}

\section{Kernel splitting using Gaussians and prolate spheroidal wave functions}
\label{sec:mollifier_choices}

We now describe two practical choices of modified biharmonic mollifiers for the
single-level splitting \eqref{eq:basic_split} and the telescoping splitting \eqref{eq:telescoping_split}. First, we consider a Gaussian-based mollifier, which serves as a reference case. In
the fast Ewald setting it recovers the Brinkman splitting used by Nguyen
et al.~\cite{nguyenFastMethodCompute2016}, and it admits explicit formulas in
Fourier space and, in three dimensions, in real space. Second, we apply the construction
\eqref{eq:general_mollifier} to obtain a compactly supported mollifier based on
prolate spheroidal wave functions (PSWFs). This choice provides substantially better
Fourier localization for a given real-space support than the Gaussian, as
demonstrated in~\cite{jiangDualspaceMultilevelKernelsplitting2025,bostromFastEwaldSummation2026,afklintebergFastSummationStokes2026,liangAcceleratingMolecularDynamics2026}. Calibrated parameters for both choices are
given in Section~\ref{sec:parameter_selection}.

\subsection{Gaussian-based kernel splitting}
\label{sec:gaussian_split}

For $d\in\{2,3\}$, the Gaussian-based splitting starts from a radial
Gaussian Laplace mollifier in $\mathbb R^d$, written as a function of
$r=|\bx|$:
\begin{align}\label{eq:Gaussian_mollifier}
\phi^G_{\sigma}(r)
:=
\frac{1}{(\sqrt{\pi}\sigma)^d}e^{-(r/\sigma)^2},
\qquad
\widehat{\phi}^G_{\sigma}(k)
=
e^{-\sigma^2 k^2/4}.
\end{align}
Using \eqref{eq:general_mollifier}, the corresponding modified biharmonic mollifier is
\begin{align}\label{eq:Gaussmollifier}
\widehat{\gamma}^G_{\sigma}(k)
=
e^{-\sigma^2k^2/4}
\left(
1+\zeta k^2
\right),
\qquad
\zeta
=
\frac{1-e^{-\sigma^2\lambda^2/4}}{\lambda^2}.
\end{align}
In the Stokes limit $\lambda\to0$, we obtain $\zeta\to\sigma^2/4$, which gives the classical Hasimoto-type biharmonic mollifier \cite{afklintebergFastEwaldSummation2014,nguyenFastMethodCompute2016}. In the
opposite limit $\lambda\to\infty$, we have $\zeta\to0$, and the modified biharmonic mollifier reduces to $\widehat{\phi}^G_\sigma(k)$. Fig.~\ref{fig:mollifiers} illustrates this transition.

For small $\lambda$, the coefficient $\zeta$ can be evaluated accurately using
the \texttt{expm1} function, available in most numerical libraries, as
\begin{align}
\zeta
=
-\frac{\operatorname{expm1}(-\sigma^2\lambda^2/4)}{\lambda^2}.
\end{align}

For the telescoping kernel splitting \eqref{eq:telescoping_split}, we define the
level-scaled mollifiers by
\begin{align}
\widehat{\gamma}_{\ell}(k)
=
\left.\widehat{\gamma}_{\sigma}^G(k)\right|_{\sigma=\sigma_\ell},
\qquad
\sigma_{\ell}
=
\sigma_0 2^{-\ell},
\qquad
\ell=0,\ldots,L.
\end{align}
This keeps the ratio $\sigma_\ell/r_\ell$ fixed. For the DMK algorithm, the root-level smoothing length $\sigma_0$ is calibrated
numerically for a given tolerance $\varepsilon$ in
Section~\ref{sec:dmk_parameter_selection}; see Table~\ref{tab:parameters}.

For the Gaussian mollifier in three dimensions, the radial coefficients in
\eqref{eq:residual_tensor_decomposition} have the closed forms~\cite[Eqs.~(20)--(21)]{nguyenFastMethodCompute2016}
\begin{align}\label{eq:Rdiag_Gauss}
\begin{split}
\bigl(R_{B_\lambda}^{\sigma}\bigr)_{\mathrm{diag}}(r)
&=
\frac{1}{8\pi\lambda^2 r^2}
\Bigg[
e^{-\lambda r}
\left(
1+\lambda r+\lambda^2 r^2
\right)
\operatorname{erfc}\!\left(
\frac{r}{\sigma}-\frac{\lambda\sigma}{2}
\right)
\\
&\quad
-2\operatorname{erfc}\!\left(\frac{r}{\sigma}\right)
+
e^{\lambda r}
\left(
1-\lambda r+\lambda^2 r^2
\right)
\operatorname{erfc}\!\left(
\frac{r}{\sigma}+\frac{\lambda\sigma}{2}
\right)
\Bigg]
\\
&\quad
-
\frac{\sigma^2+2r^2}{2\lambda^2\sigma^3\pi^{3/2}r}
e^{-r^2/\sigma^2}
\left(1-e^{-\lambda^2\sigma^2/4}\right),
\end{split}
\end{align}
and
\begin{align}\label{eq:Roffd_Gauss}
\begin{split}
\bigl(R_{B_\lambda}^{\sigma}\bigr)_{\mathrm{offd}}(r)
&=
\frac{1}{8\pi\lambda^2 r^2}
\Bigg[
-
e^{-\lambda r}
\left(
3+3\lambda r+\lambda^2 r^2
\right)
\operatorname{erfc}\!\left(
\frac{r}{\sigma}-\frac{\lambda\sigma}{2}
\right)
\\
&\quad
+6\operatorname{erfc}\!\left(\frac{r}{\sigma}\right)
-
e^{\lambda r}
\left(
3-3\lambda r+\lambda^2 r^2
\right)
\operatorname{erfc}\!\left(
\frac{r}{\sigma}+\frac{\lambda\sigma}{2}
\right)
\Bigg]
\\
&\quad
+
\frac{3\sigma^2+2r^2}{2\lambda^2\sigma^3\pi^{3/2}r}
e^{-r^2/\sigma^2}
\left(1-e^{-\lambda^2\sigma^2/4}\right).
\end{split}
\end{align}
In two dimensions, the corresponding coefficients involve integrals of Bessel functions and are therefore evaluated by quadrature of the radial transform \eqref{eq:radIFT}.

Since the Gaussian mollifier is not compactly supported,
Proposition~\ref{prop:residual_support} does not apply, and the
residual kernel is localized only up to a rapidly decaying tail. The residual kernel is evaluated directly, summing only over source points within a
cutoff distance of each target. The error from this truncation is therefore governed by the size of this
real-space tail. The following
proposition proves that the Frobenius norm in the tail region is bounded by its
Stokes limit, which makes the numerical tail estimate of Nguyen et al.\cite{nguyenFastMethodCompute2016} rigorous.

\begin{proposition}[Gaussian residual kernel bound]
\label{prop:gaussian_residual_bound}
Let $R_{S_\lambda}^{\sigma}$ be the three-dimensional Brinkmanlet residual kernel
associated with the Gaussian modified biharmonic mollifier
\eqref{eq:Gaussmollifier}, and let $R_{S_0}^{\sigma}$ denote the corresponding
Stokes-limit residual kernel. Then, for $\lambda>0$ and
$r=|\bx|\geq\sigma$,
\begin{align}
\|R_{S_\lambda}^{\sigma}(\bx)\|_F
<
\|R_{S_0}^{\sigma}(\bx)\|_F
\leq
\frac{1}{2\pi^{3/2}\sigma}
e^{-r^2/\sigma^2}.
\label{eq:gaussian_residual_bound}
\end{align}
\end{proposition}

The proof, given in Appendix~\ref{sec:gaussian_residual_proof}, rests on the
integral representation
\begin{align}\label{eq:gaussian_residual_integral}
R_{S_\lambda}^{\sigma}(\bx)
=
\sigma^4
\int_0^{1/4}\int_0^t
e^{-v\lambda^2\sigma^2}
\frac{e^{-r^2/(4t\sigma^2)}}{(4\pi t\sigma^2)^{3/2}t\sigma^2}
\left[
\left(1-\frac{r^2}{4t\sigma^2}\right)\mathbb I
+\frac{\bx\otimes\bx}{4t\sigma^2}
\right]
\d v\,\d t,
\qquad r=|\bx|>0.
\end{align}
The integrand is built from the heat kernel $e^{-r^2/(4\tau)}/(4\pi\tau)^{3/2}$ at time $\tau=t\sigma^2$ and is, up to
sign, the time derivative of the unsteady
Stokeslet~\cite{jiangIntegralEquationMethods2012}. The Brinkman parameter enters only through the factor $e^{-v\lambda^2\sigma^2}$,
which lies strictly between zero and one. For $r\geq\sigma$, the eigenvalues of the
matrix in brackets do not change sign over the integration domain, so the magnitude
of each eigenvalue of the residual kernel is strictly smaller than in the Stokes
limit. The Gaussian bound then follows by evaluating the Stokes-limit integrals.

Applying Proposition~\ref{prop:gaussian_residual_bound} at the finest level
$L$ of the DMK kernel splitting \eqref{eq:telescoping_split}, with $\sigma=\sigma_L$,
gives
\begin{align}\label{eq:R_estimate_Gauss}
\|R_L(\bx)\|_F
\leq
\frac{1}{2\pi^{3/2}\sigma_L}
e^{-r^2/\sigma_L^2},
\qquad r=|\bx|\geq\sigma_L.
\end{align}
Suppose that the residual kernel interaction is truncated beyond a real-space cutoff
radius $r_c\geq\sigma_L$, and let $\eta:=r_c/\sigma_L$. Evaluating
\eqref{eq:R_estimate_Gauss} at $r=r_c$ gives
\begin{align}\label{eq:R_estimate_Gauss_rc}
\|R_L(\bx)\|_F
\leq
\frac{\eta e^{-\eta^2}}{2\pi^{3/2}r_c},
\qquad |\bx|=r_c.
\end{align}
The exponential decay is thus set by the dimensionless ratio $\eta$, while the
prefactor gives an additional dependence on $r_c$ at fixed $\eta$. There is no
corresponding tail for a compactly supported mollifier.

\subsection{PSWF-based kernel splitting}
\label{sec:pswf_split}

For the PSWF-based splitting, we start from a Laplace mollifier constructed by
truncating the first PSWF, following
\cite{afklintebergFastSummationStokes2026,bostromFastEwaldSummation2026}.
Let $\psi_0^c$ denote the first prolate spheroidal wave function of order
zero with bandlimit $c$, and let $\lambda_0$ be the corresponding
eigenvalue, as defined in Section~\ref{sec:pswf_preliminaries}. For a support
radius $r_c$, we first define the even, compactly supported one-dimensional
function
\begin{align}
\varphi_{r_c}(x)
:=
\begin{cases}
\displaystyle
\frac{1}{r_c}
\frac{\psi_0^c(x/r_c)}
{\lambda_0\psi_0^c(0)},
& |x|\leq r_c,\\[6pt]
0,& |x|>r_c.
\end{cases}
\end{align}
The Laplace mollifier $\phi^P_{r_c}$ in $\mathbb R^d$ is then defined through
its radial Fourier transform by using the one-dimensional Fourier transform
of $\varphi_{r_c}$,
\begin{align}\label{eq:PSWF_Laplace_mollifier}
\widehat{\phi}^P_{r_c}(k)
:=
\widehat{\varphi}_{r_c}(k)
=
\frac{\psi_0^c(r_c k / c)}{\psi_0^{c}(0)},
\qquad k=|\bk|\geq0.
\end{align}
Here $\widehat\varphi_{r_c}$ is a one-dimensional Fourier transform,
whereas $\widehat\phi^P_{r_c}$ is a $d$-dimensional Fourier transform
written as a radial function of $k=|\bk|$. Thus, $\varphi_{r_c}$ and
$\phi^P_{r_c}=\mathcal H_d^{-1}[\widehat\varphi_{r_c}]$ are different
real-space objects. In particular, $\phi^P_{r_c}(r)$ is not obtained by
simply replacing $x$ by $r$ in $\varphi_{r_c}(x)$. Since $\widehat\phi^P_{r_c}(k)$ is even and entire and
satisfies \eqref{eq:radial_paley_wiener_bound} with $N=0$, $\phi^P_{r_c}$ is
supported in $B_{r_c}(0)$.

A corresponding modified biharmonic mollifier, based on
\eqref{eq:general_mollifier}, is then
\begin{align}\label{eq:PSWFmollifier}
\widehat\gamma^P_{r_c}(k)
=
\widehat\phi^P_{r_c}(k)
\left(
1+\zeta k^2
\right),
\qquad
\zeta
=
\frac{
1-
\psi_0^c(0)/\psi_0^c(\i r_c\lambda/c)
}{\lambda^2}.
\end{align}
The Stokes and large-screening limits are
\begin{align}
\lim_{\lambda\to 0}
\widehat\gamma^P_{r_c}(k)
&=
\widehat\phi^P_{r_c}(k)
\left(
1-\frac{1}{2}(\widehat\phi^P_{r_c})''(0)k^2
\right),\qquad
(\widehat\phi^P_{r_c})''(0)
=
\left(\frac{r_c}{c}\right)^2
\frac{(\psi_0^c)''(0)}{\psi_0^c(0)},\\
\lim_{\lambda\to\infty}
\widehat\gamma^P_{r_c}(k)
&=
\widehat\phi^P_{r_c}(k)
=
\frac{\psi_0^c(r_c k/c)}{\psi_0^c(0)}.
\end{align}
Here the primes on $\widehat\phi^P_{r_c}$ denote derivatives with respect to
the radial variable $k$, and
$(\widehat\phi^P_{r_c})''(0)$ is evaluated using
\eqref{eq:PSWF_secondderivative}.

For small $\lambda r_c/c$, the expression for $\zeta$ in \eqref{eq:PSWFmollifier}
suffers from cancellation, since $\psi(\i\lambda r_c/c)\approx1$ with
$\psi:=\psi_0^c/\psi_0^c(0)$. We therefore Taylor expand $\psi$ about the origin. Since $\psi$ is even,
$\psi(x)=1+a_2x^2+a_4x^4+a_6x^6+\mathcal O(x^8)$, where $a_n=\psi^{(n)}(0)/n!$, and
substitution into $\zeta$ gives
\begin{align}
\begin{split}
\zeta
=
-a_2\left(\frac{r_c}{c}\right)^2
-
(a_2^2-a_4)\lambda^2\left(\frac{r_c}{c}\right)^4
-
(a_2^3-2a_2a_4+a_6)\lambda^4\left(\frac{r_c}{c}\right)^6
+
\mathcal O\left(\lambda^6\left(\frac{r_c}{c}\right)^8\right).
\end{split}
\label{eq:zeta_small_lambda_expansion}
\end{align}
We use the expansion below a threshold in $\lambda r_c/c$ and the expression in
\eqref{eq:PSWFmollifier} otherwise. With the threshold $5\times10^{-3}$, the resulting
error in the potential is negligible for tolerances down to $10^{-12}$.

\begin{figure}[tb!]
    \centering
    \includegraphics[width=0.9\textwidth]{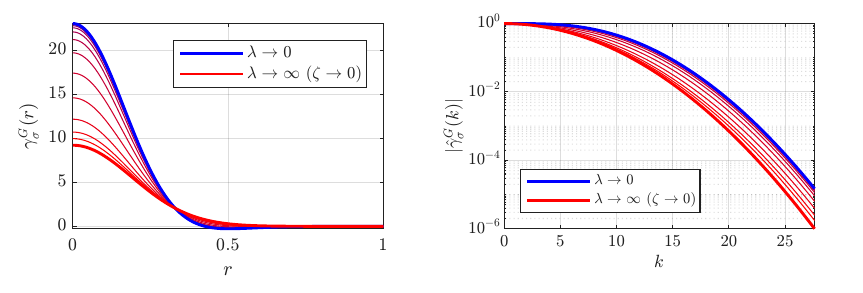}\\
    \includegraphics[width=0.9\textwidth]{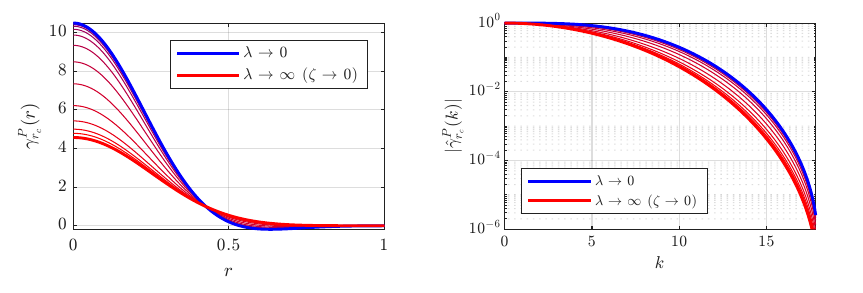}
    \caption{Modified biharmonic mollifiers in three dimensions, shown in real
    space (left) and Fourier space (right), with $\sigma=0.269$ for the Gaussian
    mollifier and $c=17.8$, $r_c=1$ for the PSWF mollifier. The PSWF
    mollifier in real space is approximated by inverting the band-limited Fourier
    representation. The curves sweep from the Stokes limit
    $\lambda\to0$ (blue) to the strongly screened limit $\lambda\to\infty$
    (red), with the limiting curves shown by thicker lines.}
    \label{fig:mollifiers}
\end{figure}

For the PSWF telescoping splitting \eqref{eq:telescoping_split}, the level-dependent
mollifiers are
\begin{align}
\widehat{\gamma}_{\ell} = \left.\widehat{\gamma}^P_{r_c}\right|_{r_c=r_{\ell}},\qquad \ell=0,\ldots,L.
\end{align}
By Proposition~\ref{prop:residual_support}, the residual kernel $R_L$ is supported in
$B_{r_L}(0)$, so truncating the exact local sum at $r_L$ introduces no real-space
truncation error. We truncate $\widehat\gamma_\ell(k)$ at $k=c/r_\ell$, and the
resulting errors are included in the parameter calibration in
Section~\ref{sec:parameter_selection}.

The following estimate bounds the Fourier-space mollifier in terms of the
ratio $\psi_0^c(1)/\psi_0^c(0)$.

\begin{proposition}[PSWF mollifier bound]
\label{prop:pswf_mollifier_bound}
Let $d\in\{2,3\}$, $c\geq\sqrt{3}$, $r_c>0$, and $\lambda>0$.
The modified biharmonic mollifier \eqref{eq:PSWFmollifier} satisfies
\begin{align}\label{eq:pswf_mollifier_tail_bound}
|\widehat\gamma^P_{r_c}(k)|
\leq (1+\zeta k^2)\frac{c}{r_c k}\frac{\psi_0^c(1)}{\psi_0^c(0)}
\leq (1+\zeta k^2)\frac{\psi_0^c(1)}{\psi_0^c(0)},
\qquad k\geq c/r_c,
\end{align}
where $\zeta$ is given in \eqref{eq:PSWFmollifier}.
\end{proposition}

\begin{proof}
For $c\geq\sqrt{3}$, Lemma~4 of
\cite{bostromFastEwaldSummation2026} gives
$|\psi_0^c(x)|\leq\psi_0^c(1)/x$ for $x\geq1$.
Using \eqref{eq:PSWF_Laplace_mollifier}, we obtain
\begin{align}\label{eq:pswf_profile_tail_bound}
|\widehat\phi^P_{r_c}(k)|
\leq \frac{\psi_0^c(1)}{\psi_0^c(0)}\frac{c}{r_c k},
\qquad k\geq c/r_c.
\end{align}
The positivity and evenness of $\psi_0^c$ on $[-1,1]$, together with
\eqref{eq:PSWF_integral}, imply
$\psi_0^c(\i r_c\lambda/c)>\psi_0^c(0)$ for $\lambda>0$, so that
$\zeta>0$. Multiplying \eqref{eq:pswf_profile_tail_bound} by
$1+\zeta k^2$ and using \eqref{eq:PSWFmollifier} gives the first inequality.
The second follows from $c/(r_c k)\leq1$ for $k\geq c/r_c$.
\end{proof}

Inserting this bound into \eqref{eq:brinkmanlet_fourier_bound}, \eqref{eq:W0corr_fourier_bound}, and \eqref{eq:diff_fourier_bound}
gives explicit bounds on the kernels beyond the Fourier cutoffs, and hence on the truncation error \eqref{eq:fourier_truncation_bound}. The quadratic factor is compensated by the
denominators, leaving a factor of at most $k^{-2}+\zeta$, where
$0<\zeta<\lambda^{-2}$. Since $\psi_0^c(1)/\psi_0^c(0)\approx A\sqrt{c}\,e^{-c}$, with $A\approx3.42$ obtained
from a least-squares fit for $7\leq c\leq35$
in~\cite[Appendix~A]{bostromFastEwaldSummation2026}, these bounds decay exponentially
with $c$ for fixed $\lambda>0$ and fixed spatial scales, at the cost of a larger Fourier
bandwidth.

\begin{figure}[tb!]
    \centering
    \includegraphics[width=0.9\textwidth]{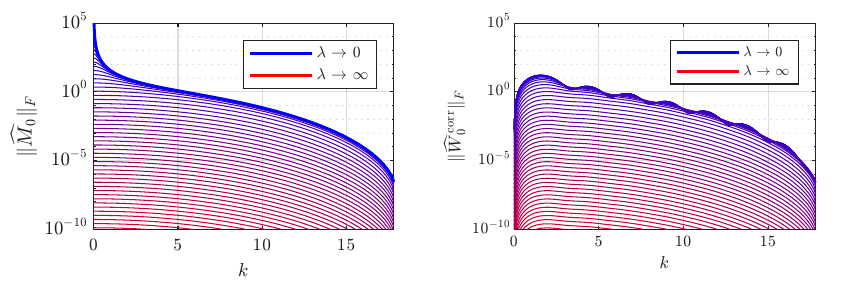}\\
    \includegraphics[width=0.9\textwidth]{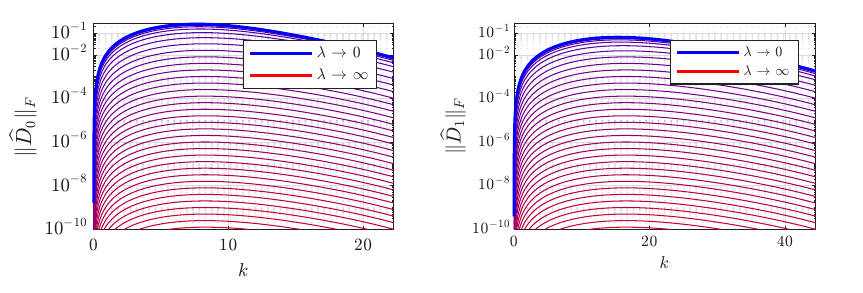}\\
    \includegraphics[width=0.9\textwidth]{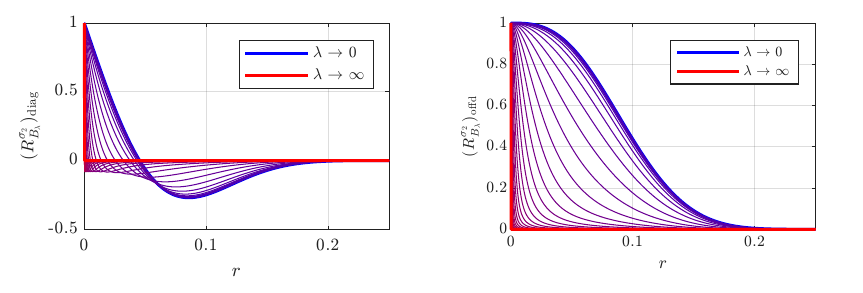}
    \caption{Components of the Brinkman-DMK kernel splitting using the modified
    biharmonic PSWF mollifier with $c=17.8$. All kernels are scaled by $8\pi$.
Top row: Frobenius norms of the Fourier transforms of the mollified kernel
(left) and the corrected windowed kernel (right).
Middle row: Frobenius norms of the Fourier transforms of the difference
kernels for $\ell=0$ (left) and $\ell=1$ (right).
Bottom row: radial coefficients of the finest-level residual kernel $R_2$
in \eqref{eq:residual_tensor_decomposition}.
In all panels, the blue-to-red curves correspond to increasing values of the
Brinkman parameter $\lambda$, with a factor of $\sqrt{2}$ between consecutive
positive values.}
    \label{fig:PSWF_kernels}
\end{figure}

Fig.~\ref{fig:mollifiers} compares the Gaussian and PSWF mollifiers for a sweep of
$\lambda$. For the parameters shown, the Fourier transforms reach $10^{-6}$ at
approximately $k=18$ for the PSWF mollifier and $k=28$--$30$ for the Gaussian
mollifier, so the PSWF mollifier requires substantially fewer Fourier modes, and its
cutoff varies less with $\lambda$. Fig.~\ref{fig:PSWF_kernels} shows the corresponding
PSWF-based kernels for $L=2$ (Gaussian kernels show the same qualitative behavior). The
Fourier magnitudes decrease as $\lambda$ increases, and the residual coefficients
become strongly localized on the screening length $\lambda^{-1}$ when
$\lambda r_L\gg1$.

\subsection{Evaluation of the residual kernel and the large-\texorpdfstring{$\lambda$}{lambda} regime}
\label{sec:large_lambda}

In DMK, the interactions between neighboring leaf boxes are evaluated with the
residual kernel $R_L$ for $0<|\bx|\leq r_L$. In fast Ewald summation, the local sum
$\bu^{\mathrm{local}}$ is evaluated similarly, with $R_L$ and $r_L$ replaced by
$R_{S_\lambda}^\sigma$ and $r_c$. For the
PSWF mollifier, $R_L$ has no closed form and must be computed numerically. Since this
is too costly for every source--target pair, the kernel is precomputed as a Chebyshev
interpolant on $[0,r_L]$, see Remark~10 in\cite{afklintebergFastSummationStokes2026}.
Computing this interpolant directly from $\widehat R_L$ is impractical for two reasons. First, $\widehat R_L$
decays only as $k^{-2}$ once $k\gg\lambda$, so its inverse Fourier transform converges
slowly. Second, for large $\lambda$, parts of $R_L$ vary on the length scale
$\lambda^{-1}$ near the origin, as seen in Fig.~\ref{fig:PSWF_kernels}, which would
require increasingly fine resolution. Instead, we write
\begin{align}\label{eq:RL_split}
R_L(\bx)=S_\lambda(\bx)-M_L(\bx),
\end{align}
and interpolate only the smooth part $M_L$. The sharply varying part $S_\lambda$ is
evaluated analytically by \eqref{eq:Brinkmanlet_explicit}, with the expansions in
Appendix~\ref{sec:small_lambda_expansions} for small $\lambda r$. This evaluation is
accurate to any prescribed tolerance for all $\lambda$ and $r$, independently of the
resolution of the interpolant. The inverse transform of $\widehat M_L$ converges
rapidly, since it decays as the mollifier. By \eqref{eq:Bcorr}, for
$0<|\bx|\leq r_L$, we have
\begin{align}\label{eq:residual_operator_split}
M_L(\bx)
\approx
\bigl(\nabla\otimes\nabla-\mathbb I\Delta\bigr)
\mathcal P_L\Bigl[\mathcal H_d^{-1}\bigl[
\widehat B_\lambda^{\mathrm{corr}}\widehat\gamma_{\sigma_L}\bigr]\Bigr](\bx)
+
2(d-1)b\,\mathbb I,
\end{align}
where $\mathcal P_L$ denotes Chebyshev interpolation on $[0,r_L]$, and the last term
accounts for the correction in \eqref{eq:Bcorr}. The approximation comes from the
interpolation and, for a mollifier that is not compactly supported, the omitted tail. Here $B_\lambda^{\mathrm{corr}}$ only
serves to remove the singularity of $\widehat B_\lambda$ at $k=0$, and any
$\tilde C\geq2r_L$ gives the same result. The evaluation is therefore the same for
free-space and periodic problems. The inverse transform
$\mathcal H_d^{-1}$ is evaluated at the interpolation nodes by quadrature of
\eqref{eq:radIFT}, and the interpolant is differentiated analytically. This gives high
accuracy, since the mollified kernel is smooth and the mollifier localizes it in
Fourier space.

For the Gaussian mollifier, $R_L$ is given in closed form by
\eqref{eq:Rdiag_Gauss} and \eqref{eq:Roffd_Gauss}, but these expressions suffer from
cancellation for small $\lambda$. We therefore use \eqref{eq:RL_split} and
\eqref{eq:residual_operator_split} for the Gaussian mollifier as well.

\section{Fast summation algorithms and parameter selection}
\label{sec:parameter_selection}

We now implement the Gaussian and PSWF splittings of Section~\ref{sec:mollifier_choices} in the DMK and fast Ewald algorithms, and give calibrated parameters for both methods. For the prescribed tolerances $10^{-3}$, $10^{-6}$, $10^{-9}$, and $10^{-12}$, the
parameters are determined through numerical sweeps at fixed values of $\lambda$. Both methods are described and calibrated in three
dimensions. Accuracy is measured by the relative $2$-norm error
\begin{align}\label{eq:rel_l2}
    E
    =
    \frac{\|\bu-\bu_{\mathrm{ref}}\|_2}{\|\bu_{\mathrm{ref}}\|_2},
\end{align}
where $\bu$ is the computed potential and $\bu_{\mathrm{ref}}$ a reference solution. The
robustness of the resulting $\lambda$-independent choices is examined in
Section~\ref{sec:numerical_results}.

\subsection{The DMK algorithm and parameter selection}
\label{sec:dmk_parameter_selection}

Inserting \eqref{eq:telescoping_split} into \eqref{eq:Brinkman_sum} divides the
potential into a root-level far-field sum with kernel $M_0$, difference sums with
kernels $D_\ell$, and a local sum with kernel $R_L$. We evaluate these sums with the
adaptive DMK algorithm~\cite{jiangDualspaceMultilevelKernelsplitting2025,
krantzFastSummationRectangular2026}, following
\cite[Section~6.1]{afklintebergFastSummationStokes2026} for the interaction lists and
level restriction. Source strengths are anterpolated to tensor-product proxy grids with
$p$ nodes in each direction and passed upward through the tree. The kernels $M_0$ and $D_\ell$
are applied in Fourier space, the latter between colleague boxes, and the
resulting fields are passed downward and interpolated to the targets. In free space,
$M_0$ is replaced by the corrected windowed kernel
$W_0^{\mathrm{corr}}$ and the constant correction in \eqref{eq:windowed_far_field}. The residual
kernel is evaluated directly between neighboring leaf boxes, using the precomputed interpolant from Section~\ref{sec:large_lambda}. Compared with the Stokes
case, only the kernels change, although the difference kernels depend on $\lambda$ and
are not scale invariant. When a target coincides with a source, $\bx_i=\by_i$, the
self-interaction through $M_L$ is removed by adding
$-\bigl(\lim_{\bx\to\bzero}M_L(\bx)\bigr)\bm\rho_i$.

Fourier integrals of the form \eqref{eq:fourier_integral} are truncated and discretized
by tensor-product trapezoidal rules. Following the standard DMK
method~\cite{jiangDualspaceMultilevelKernelsplitting2025}, the grid for
$D_\ell$ has spacing $h_\ell=2\pi/(3r_\ell)$ and
cutoff $K_{\max}/r_{\ell+1}$ in each coordinate direction, so the number of
Fourier modes is independent of $\ell$. We use $K_{\max}=c$ for the PSWF
splitting~\cite[Section~7]{afklintebergFastSummationStokes2026}, while $K_{\max}$
is a chosen numerical cutoff for the Gaussian splitting. For triply periodic problems, no
window is needed, and $M_0$ is evaluated directly as a Fourier series with wave vectors
$\bk\in2\pi\mathbb Z^3$, using the $N_{\mathrm{per}}$ modes with $|k_i|<K_{\max}$ in
each direction. Hence $N_{\mathrm{per}}\approx K_{\max}/\pi$, whereas
$N_1\approx6K_{\max}/\pi$. The factor of six arises because the difference grids have
three times finer spacing, so that the periodic images of the localized kernels do not
reach the targets, and twice the cutoff, set by the finer mollifier
$\widehat\gamma_{\ell+1}$. In the periodic case, the spacing is set by the periodicity
of the problem itself.

Accuracy is controlled by $p$, the mollifier shape parameter ($c$ for PSWF and
$\sigma_0$ for Gaussian), and the Fourier resolution. Following the procedure for Stokes
DMK~\cite{afklintebergFastSummationStokes2026}, we calibrate at $\lambda=1$, using
$N=100$ uniformly distributed random points in $\Omega$ as both sources
and targets, with source strengths whose components are uniformly distributed
on $[-1/2,1/2]$ and adjusted to zero net strength. We sweep $p=2,\ldots,70$ and
$n=2,\ldots,60$, with $c=n\pi/3$ for PSWF and $\sigma_0=\sqrt{6/(\pi n)}$ for Gaussian,
and measure the error $E$ against direct summation. For each tolerance $\varepsilon\in\{10^{-3},10^{-6},10^{-9},10^{-12}\}$, we select the
candidate with $E\leq\varepsilon$ that has the smallest $p$, followed by the smallest
Fourier resolution. Table~\ref{tab:parameters} lists the resulting parameters, which remain accurate for larger $N$, as shown in Section~\ref{sec:accuracy}. Since its optimal value depends
on the implementation and hardware, the leaf size $n_s$ is selected separately through timing experiments.

\begin{table}[th!]
    \centering
    \caption{Calibrated parameter values for the Brinkman splitting in the DMK framework. The columns
    $(c,p,N_1,N_{\mathrm{per}})$ correspond to the PSWF splitting using
    \eqref{eq:PSWFmollifier}, while
    $(\sigma_0,p^{\mathrm G},N_1^{\mathrm G},
    N_{\mathrm{per}}^{\mathrm G})$ correspond to the Gaussian splitting using
    \eqref{eq:Gaussmollifier}. Here $N_1$ and $N_1^{\mathrm G}$ denote the total numbers of
    Fourier modes in each direction for the difference kernels, corresponding to $n_f$
    in~\cite{afklintebergFastSummationStokes2026}, and $N_{\mathrm{per}}$ and
    $N_{\mathrm{per}}^{\mathrm G}$ the root-level grid sizes for triply periodic problems.
    For free-space problems, the root-level windowed kernel uses a separate Fourier grid.}
    \label{tab:parameters}
    \small
\setlength{\tabcolsep}{8pt}
\renewcommand{\arraystretch}{1.1}
\begin{tabular}{cccccccccc}
\toprule
$\varepsilon$ & $\log(1/\varepsilon)$ & $c$ & $p$ & $N_1$ & $N_{\mathrm per}$ & $\sigma_0$ & $p^{\mathrm G}$ & $N_1^{\mathrm G}$ & $N_{\mathrm per}^{\mathrm G}$ \\
\midrule
$10^{-3}$ & 6.908 & 9.425 & 11 & 17 & 3 & 0.3833 & 14 & 25 & 5 \\
$10^{-6}$ & 13.82 & 16.76 & 22 & 31 & 5 & 0.2612 & 30 & 55 & 9 \\
$10^{-9}$ & 20.72 & 24.09 & 33 & 45 & 7 & 0.2132 & 46 & 83 & 13 \\
$10^{-12}$ & 27.63 & 31.42 & 43 & 59 & 9 & 0.1847 & 62 & 111 & 19 \\
\bottomrule
\end{tabular}
\end{table}

\subsection{Fast Ewald summation and parameter selection}
\label{sec:fast_ewald}

Fast Ewald summation is the single-grid counterpart of the multilevel splitting, with
$S_\lambda=M_0+R_0$ and the scale $r_0$ replaced by the residual kernel cutoff
$r_c>0$. We consider the triply periodic sum \eqref{eq:Brinkman_sum_periodic}. Singly and doubly periodic cases
can be treated as described by Bagge and Tornberg\cite{baggeFastEwaldSummation2023}. The sum is split as in
\eqref{eq:split_terms}, with $M_{S_\lambda}^\sigma=M_0$ and $R_{S_\lambda}^\sigma=R_0$.
The local sum $\bu^{\mathrm{local}}$ is restricted to $0<|\bx_i-\by_j+\bp|\leq r_c$
and evaluated directly. The far-field sum $\bu^{\mathrm{far}}$ is truncated to the wave
vectors $\bk=2\pi\bm j$ with $\bm j\in\{-n_F,\ldots,n_F\}^3\setminus\{\bzero\}$, for
a Fourier half-width $n_F$, and approximated with the standard particle--mesh
algorithm\cite{hockneyComputerSimulationUsing1988,essmannSmoothParticleMesh1995,lindboSpectralAccuracyFast2011}: the
source strengths are spread to a uniform grid with $m=2n_F+1$ points and spacing
$h=1/m$ in each direction using a window function $\varphi$, transformed by an FFT,
multiplied by the influence function
$\widehat{M}_{0}(\bk)/\widehat\varphi(\bk)^2$, transformed back, and
interpolated to the targets with the same window. A combination of type-1 and type-2 nonuniform fast Fourier transforms\cite{duttFastFourierTransforms1993,barnettParallelNonuniformFast2019a,keinerUsingNFFTSoftware2009} can also be used\cite{hedmanEwaldSummationBased2006,nestlerFastEwaldSummation2015}.
Following\cite{bostromFastEwaldSummation2026,liangAcceleratingMolecularDynamics2026}, we use the PSWF and Gaussian window functions $\varphi^{\mathrm{P}}$ and $\varphi^{\mathrm{G}}$,
\begin{align}
\varphi^{\mathrm{P}}(\bx) &= \begin{cases}
\prod_{j=1}^3\dfrac{\psi_0^{c_w}(x_j/\alpha)}{\psi_0^{c_w}(0)},&\bx \in[-\alpha,\alpha]^3,\\[5pt]
0,& \text{otherwise}
\end{cases}
\qquad \hat{\varphi}^{\mathrm{P}}(\bk) = (\alpha \lambda_0)^3\prod_{j=1}^3\frac{\psi_0^{c_w}(\alpha k_j/c_w)}{\psi_0^{c_w}(0)},\\[5pt]
\varphi^{\mathrm{G}}(\bx) &= e^{-\beta^{\mathrm{G}}P(|\bx|/\alpha)^2},\qquad \hat{\varphi}^{\mathrm{G}}(\bk) = \alpha^3 \left(\frac{\pi}{\beta^{\mathrm{G}}P}\right)^{3/2}e^{-\alpha^2|\bk|^2/(4\beta^{\mathrm{G}}P)}.
\end{align}
Here $P$ is the number of grid points in the window support along each direction,
$\alpha=Ph/2$ is the window half-width, $c_w$ and $\beta^{\mathrm G}P$ are the window
shape parameters, and $\lambda_0$ is the eigenvalue associated with $c_w$. The Gaussian
window is truncated to $[-\alpha,\alpha]^3$ during spreading and interpolation, while the Fourier
transform of the untruncated Gaussian is used for $\widehat\varphi$ in the influence
function.

We calibrate with $N=1000$ particles, using uniformly
distributed random positions and independent standard normal source-strength components with
the mean of each component subtracted. For PSWF, we use $r_c=0.1$, $n_F=2,\ldots,60$, $P=2,\ldots,30$, and
$c_w=a\pi P/2$ with $a\in\{1.00,1.05,\ldots,1.50\}$, swept jointly with $n_F$ and $P$. For Gaussian, we use $r_c=0.2$, $n_F=2,\ldots,47$, $P=2,\ldots,30$,
and $\beta^{\mathrm G}\in\{0.9,1.0,\ldots,1.6,1.8\}$. The splitting parameters are tied to
the Fourier cutoff $K_F=2\pi n_F$ through $c_s=K_Fr_c$, where $c_s$ denotes the PSWF
parameter of the mollifier, and $r_c/\sigma=\sqrt{K_Fr_c/2}$. The reference solutions are
computed by direct Ewald summation, in which $\bu^{\mathrm{far}}$ is summed explicitly
over the truncated wave vectors. They use a PSWF splitting, the same $r_c$, and $n_F=75$ and
$n_F=88$ for the PSWF and Gaussian calibrations, respectively, with
$c_s^{\mathrm{ref}}=2\pi n_F r_c$.

For each tolerance, we select the cheapest combination with $E\le\varepsilon$, where the cost is estimated by $m^3\log(m^3)+2NP^3$. The Gaussian and PSWF parameters, $(n_F,P,\beta^{\mathrm G})$ and $(n_F,P,a)$, are selected at $\lambda=1$ and $\lambda=10$, respectively. In case of a tie, we take the smallest $E$ for Gaussian and the smallest $a$ for PSWF. For PSWF, we also require $E\le\varepsilon$ for all tested cutoffs $r_c\in[0.05,0.3]$ and, at $r_c=0.2$, for all tested $\lambda$.

For PSWF, a row of Table~\ref{tab:fast_ewald_parameters} labeled $\varepsilon$ gives
$E\approx\varepsilon$. For Gaussian, the noncompact residual kernel introduces an
additional dependence on $r_c$, as discussed in Section~\ref{sec:gaussian_split}.
Motivated by the $1/r_c$ factor in the kernel bound \eqref{eq:R_estimate_Gauss_rc}, we use the empirical scaling
$(r_c/r_{\mathrm{ref}})E\approx\varepsilon$ with $r_{\mathrm{ref}}=0.2$, which is tested
in Section~\ref{sec:accuracy}. The table reports the nondimensional combinations
$K_Fr_c$ and $r_c/\sigma$. For a box of side length $L$, a tabulated value $q=K_Fr_c$
gives $n_F=\lceil qL/(2\pi r_c)\rceil$, $m=2n_F+1$, and $h=L/m$.

\begin{table}[!htbp]
    \centering
    \caption{Calibrated parameter values for triply periodic fast Ewald summation using the Brinkman splitting. The tolerance $\varepsilon$ refers to the relative error $E$ for PSWF and to the scaled error $(r_c/r_{\mathrm{ref}})E$ for Gaussian, where $r_{\mathrm{ref}}=0.2$. The parameters are given in nondimensional form and are independent of $\lambda$. The columns $(c_s, c_w, P^{\mathrm P}, K_F^{\mathrm P} r_c)$ correspond to the full PSWF setup, with PSWF used both in the splitting and for spreading/interpolation, while $(r_c/\sigma,\beta^{\mathrm G}, P^{\mathrm G},K_F^{\mathrm G} r_c)$ correspond to the full Gaussian setup.}
    \label{tab:fast_ewald_parameters}
    \small
\setlength{\tabcolsep}{8pt}
\renewcommand{\arraystretch}{1.1}
\begin{tabular}{cccccccccc}
\toprule
$\varepsilon$ & $\log(1/\varepsilon)$ & $c_s$ & $c_w$ & $P^{\mathrm P}$ & $K_F^{\mathrm P} r_c$ & $r_c/\sigma$ & $\beta^{\mathrm G}$ & $P^{\mathrm G}$ & $K_F^{\mathrm G} r_c$ \\
\midrule
$10^{-3}$ & 6.908 & 10.05 & 9.032 & 5 & 10.05 & 2.746 & 1.3 & 6 & 15.08 \\
$10^{-6}$ & 13.82 & 17.59 & 16.26 & 9 & 17.59 & 4.042 & 1.3 & 11 & 32.67 \\
$10^{-9}$ & 20.72 & 25.13 & 23.48 & 13 & 25.13 & 4.756 & 1.2 & 17 & 45.24 \\
$10^{-12}$ & 27.63 & 32.04 & 31.10 & 18 & 32.04 & 5.434 & 1.2 & 23 & 59.06 \\
\bottomrule
\end{tabular}
\end{table}

\FloatBarrier
\section{Numerical results}
\label{sec:numerical_results}

We perform numerical experiments in three dimensions, with three purposes. First, we assess the accuracy obtained with the calibrated parameters in Tables~\ref{tab:parameters} and~\ref{tab:fast_ewald_parameters} over a wide range of Brinkman parameters and problem sizes. We also extend the tests far into the strongly screened regime, with $\lambda$ up to $10^{72}$, to examine accuracy and scaling. Second, we present timing results and compare the Brinkman implementation with the Stokes implementation of~\cite{afklintebergFastSummationStokes2026}. Finally, as a physical test case, we consider a stationary sphere in a uniform Brinkman flow and compare the computed centerline velocity with the analytical solution for a range of $\lambda$, from nearly Stokes flow to strong screening.

The MATLAB implementation of DMK~\cite{dmk-matlab} was extended with the
Brinkman kernels and fast Ewald routines.
The same kernels were then implemented in the C++ DMK code\cite{flatiron-dmk} for parameter validation and timing experiments. Since the Brinkman kernels are not scale invariant (Section~\ref{sec:dmk_parameter_selection}), the Fourier scaling, the difference kernels, and the residual interpolants are precomputed separately at every level.
All timing results were measured on an AMD EPYC 9655P CPU running at
2.60~GHz using one thread. The C++ code was compiled in Release mode with
the \texttt{-O3} optimization level and native-architecture optimization.
Each configuration was preceded by one warm-up run
and then measured three times. The scaling curves report the minimum total
runtime, while the stage timings report arithmetic means over the measured
runs.

\subsection{Accuracy}
\label{sec:accuracy}

We study the accuracy obtained for the parameter choices reported in
Tables~\ref{tab:parameters} and~\ref{tab:fast_ewald_parameters}. The tests use
the relative $2$-norm error defined in \eqref{eq:rel_l2}, with direct summation
as reference for DMK. For fast Ewald summation, the reference solution is computed with the same method, using the PSWF splitting and PSWF window of
Section~\ref{sec:fast_ewald} with $r_c=0.2$, Fourier half-width $n_F=80$,
and $c_s=c_w=2\pi n_F r_c$. The window support is between $P=28$ and $P=40$, depending on the test. In the
$N$-sweep, the reference is evaluated at a fixed subset of $1000$ targets. In the $r_c$-sweep, the reference uses the same $r_c$ as the test and a larger $n_F$. These values are not tuned;
they are simply chosen well above the largest calibrated values in
Table~\ref{tab:fast_ewald_parameters}. For $N=1000$ and
$\lambda\in\{10^{-3},1,100\}$, the reference agrees with direct Ewald
summation with $n_F=88$ to a relative difference below $10^{-14}$.
For the tested fast Ewald method, the Fourier grid size parameter $n_F$
is obtained from the nondimensional parameters by upward rounding, as
described in Section~\ref{sec:fast_ewald}.

\begin{figure}[tb!]
    \centering
    \includegraphics[width=\textwidth]{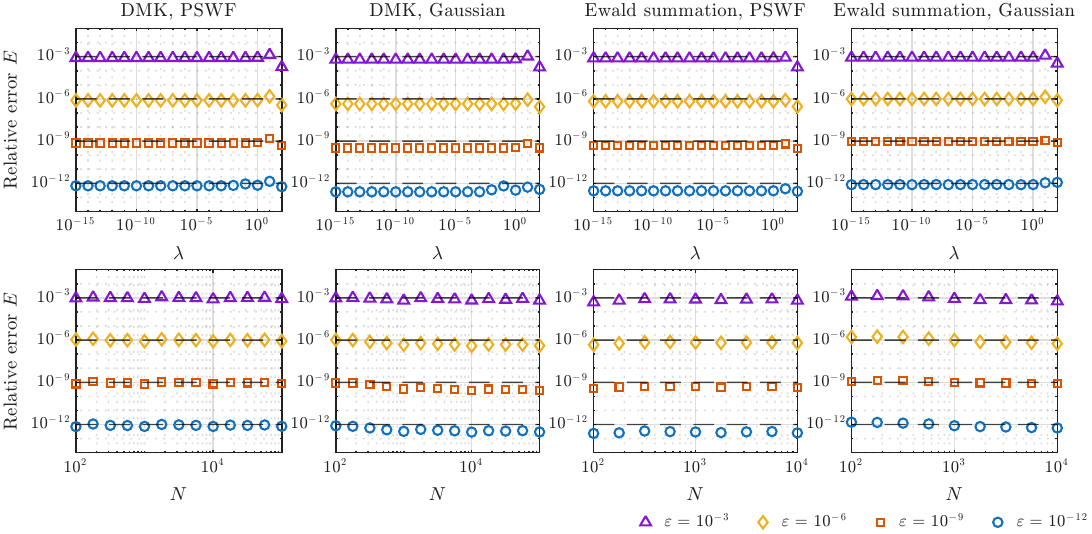}
    \caption{Accuracy as a function of the Brinkman parameter $\lambda$ and
    the number of sources $N$, using the calibrated parameters for
    $\varepsilon\in\{10^{-3},10^{-6},10^{-9},10^{-12}\}$ given in
    Tables~\ref{tab:parameters} and~\ref{tab:fast_ewald_parameters}. For fast
    Ewald, all plots use $r_c=0.2$. Top row: relative $2$-norm error versus
    $\lambda\in[10^{-15},100]$ for fixed $N=1000$. Bottom row: relative
    $2$-norm error versus $N$ over the ranges shown, for fixed $\lambda=1$.}
    \label{fig:accuracy}
\end{figure}

Fig.~\ref{fig:accuracy} shows the errors obtained with the calibrated
parameters for varying $\lambda$ and $N$, covering a range of representative
computational setups. To study the dependence on $\lambda$, we consider
small to moderate values in the interval $[10^{-15},100]$ at fixed
$N=1000$; the large-$\lambda$ regime is treated separately below. The
dependence on problem size is examined over the method-dependent ranges shown
in the lower panels at fixed $\lambda=1$. For the fast Ewald method, the real-space cutoff radius is
fixed at $r_c=0.2$. These choices avoid combining multiple extreme parameter
values in the same test while maintaining sufficient resolution. The measured
errors are compared with the tolerance levels used in the calibration, also for Gaussian Ewald, since its scaled error equals $E$ for $r_c=r_{\mathrm{ref}}$.

\begin{figure}[tb!]
\centering
\includegraphics[width=\textwidth]{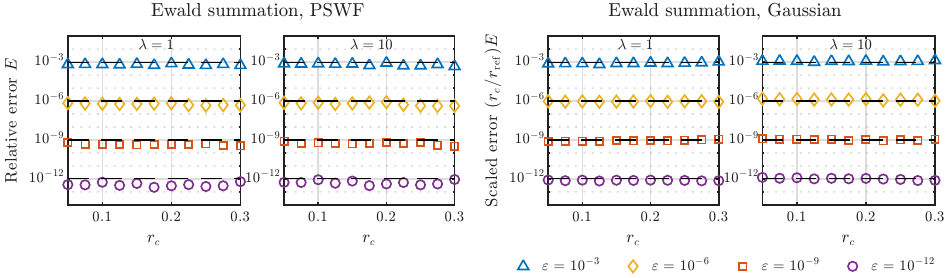}
\caption{Accuracy of the fast Ewald method as a function of the cutoff radius
$r_c$, using the calibrated parameter values from
Table~\ref{tab:fast_ewald_parameters}. The tests are performed at fixed
$N=1000$ for $\lambda=1$ and $\lambda=10$. Left: PSWF splitting, where the relative
$2$-norm error is shown directly and no additional scaling with $r_c$ is used.
Right: Gaussian splitting, where the scaled error
$(r_c/r_{\mathrm{ref}})E$, with $r_{\mathrm{ref}}=0.2$, is shown according to
the error scaling used for the Gaussian parameters. The results
show that the tabulated nondimensional parameters remain valid over the tested
range $r_c\in[0.05,0.3]$.}
\label{fig:accuracy_rc}
\end{figure}

To test whether the nondimensional fast Ewald parameter choices are robust with respect to the real-space cutoff, we also vary $r_c$. This is an important validation of Table~\ref{tab:fast_ewald_parameters}, since the table is intended to give parameter values that can be used across a range of cutoff radii. Fig.~\ref{fig:accuracy_rc} shows the results for $N=1000$ and
$\lambda\in\{1,10\}$ as the cutoff radius $r_c$ is varied over
$[0.05,0.3]$. For the PSWF splitting, no additional $r_c$-dependent scaling is required, and the relative $2$-norm error remains close to the prescribed tolerance levels throughout the tested range.

For the Gaussian splitting, we use the empirical error scaling discussed in Section~\ref{sec:fast_ewald}. Accordingly, we plot the scaled error $(r_c/r_{\mathrm{ref}})E$, with
$r_{\mathrm{ref}}=0.2$. After this rescaling, the Gaussian error curves align with the prescribed tolerance levels, supporting the scaling for the tested source distributions and cutoff radii.

\subsubsection{Large-\texorpdfstring{$\lambda$}{lambda} behavior}
\label{sec:large_lambda_results}

\begin{figure}[tb!]
    \centering
    \includegraphics[width=0.885\linewidth]{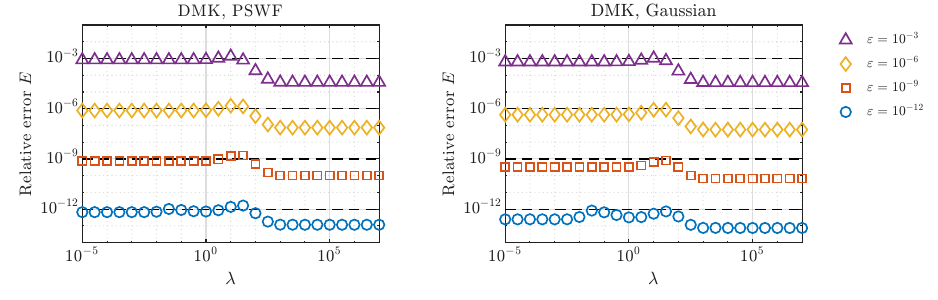}\\[5pt]
    \includegraphics[width=0.885\linewidth]{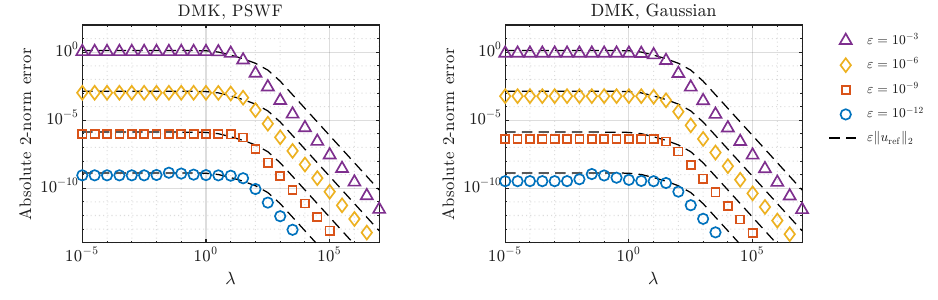}
    \caption{Large-$\lambda$ behavior of the Brinkman-DMK method for
    $N=1000$. Top row: relative $2$-norm error for the PSWF and Gaussian
    splittings, with dashed lines showing the requested tolerances. Bottom row:
    corresponding absolute $2$-norm errors; the dashed curves show
    $\varepsilon\|\bu_{\mathrm{ref}}\|_2$. As the strongly screened regime
    is approached, the absolute errors decrease approximately as
    $\lambda^{-2}$. Once both the numerical error and the reference solution
    have reached this scaling, the relative errors approach nearly constant
    levels below the requested tolerances.}
    \label{fig:large_lambda_dmk}
\end{figure}

The tests above cover $\lambda\leq100$. We now extend them to the strongly screened regime $\lambda\gg1$. Fig.~\ref{fig:large_lambda_dmk} shows the relative and absolute $2$-norm errors for $\lambda$ up to $10^7$, using the
calibrated DMK parameters from Table~\ref{tab:parameters}. As $\lambda$ increases, the errors first decrease and then approach nearly constant levels below the requested tolerances. This behavior is similar for the PSWF and Gaussian splittings. Fast Ewald summation
with the parameters in Table~\ref{tab:fast_ewald_parameters} shows similar
behavior. Indeed, for both methods the relative errors remain on the same plateau
for $\lambda$ up to $10^{72}$ (not shown), provided that the closed-form
expressions in Appendix~\ref{sec:small_lambda_expansions} are evaluated as
described there.

The lower panels of Fig.~\ref{fig:large_lambda_dmk} show the corresponding absolute errors together with $\varepsilon\|\bu_{\mathrm{ref}}\|_2$. In the strongly screened regime, the velocity satisfies
$|\bu(\bx)|=\O(\lambda^{-2})$ away from the sources, so that
$\|\bu_{\mathrm{ref}}\|_2=\O(\lambda^{-2})$, and a fixed relative tolerance requires the
absolute error to decrease at the same rate. The absolute errors also follow this
$\lambda^{-2}$ scaling, but reach it earlier than the reference solution. This explains the decrease in relative error during the transition to the strongly screened regime. Once both quantities scale as $\lambda^{-2}$, the
relative errors level off.

These results also verify the residual kernel treatment described in
Section~\ref{sec:large_lambda}. Separating the sharply varying Brinkmanlet $S_\lambda$ from the smooth interpolated part avoids a loss of accuracy as
the residual kernel becomes increasingly localized. If the full residual
kernel is interpolated instead, the relative errors of both methods stagnate
for $\lambda\gtrsim10^4$ at a level that is independent of the requested
tolerance and grows with $\lambda$ (not shown). With this treatment, the same
$\lambda$-independent parameter sets remain accurate over the full tested
range, from the Stokes limit to strong screening.

\subsection{Runtime scaling}
\label{sec:numerical_runtime}

With the accuracy established, we turn to the computational cost. As reference, we use the PSWF Stokes splitting of\cite{afklintebergFastSummationStokes2026}, whose implementation has been benchmarked against the FMM code PVFMM\cite{malhotraPVFMMParallelKernel2015}, and compare it with the Brinkman PSWF splitting in the same C++ code\cite{flatiron-dmk}. Source and target points are placed either on a perturbed sphere, obtained by applying small radial perturbations to points on the unit sphere, or in a uniform volume distribution, with equal numbers of sources and targets. The sphere geometry matches the established DMK timing tests for surface-supported point distributions used in the original DMK~\cite{jiangDualspaceMultilevelKernelsplitting2025} and Stokes-DMK~\cite{afklintebergFastSummationStokes2026} benchmarks. Such distributions arise naturally after discretizing boundary-integral or regularized-force representations on surfaces\cite{pozrikidisBoundaryIntegralSingularity1992,cortezComputationThreedimensionalBrinkman2010}. The uniform volume distribution provides a complementary test of an approximately homogeneous case.

\begin{figure}[tb!]
  \centering
  \setlength{\unitlength}{1mm}
  \includegraphics[width=0.9\textwidth]{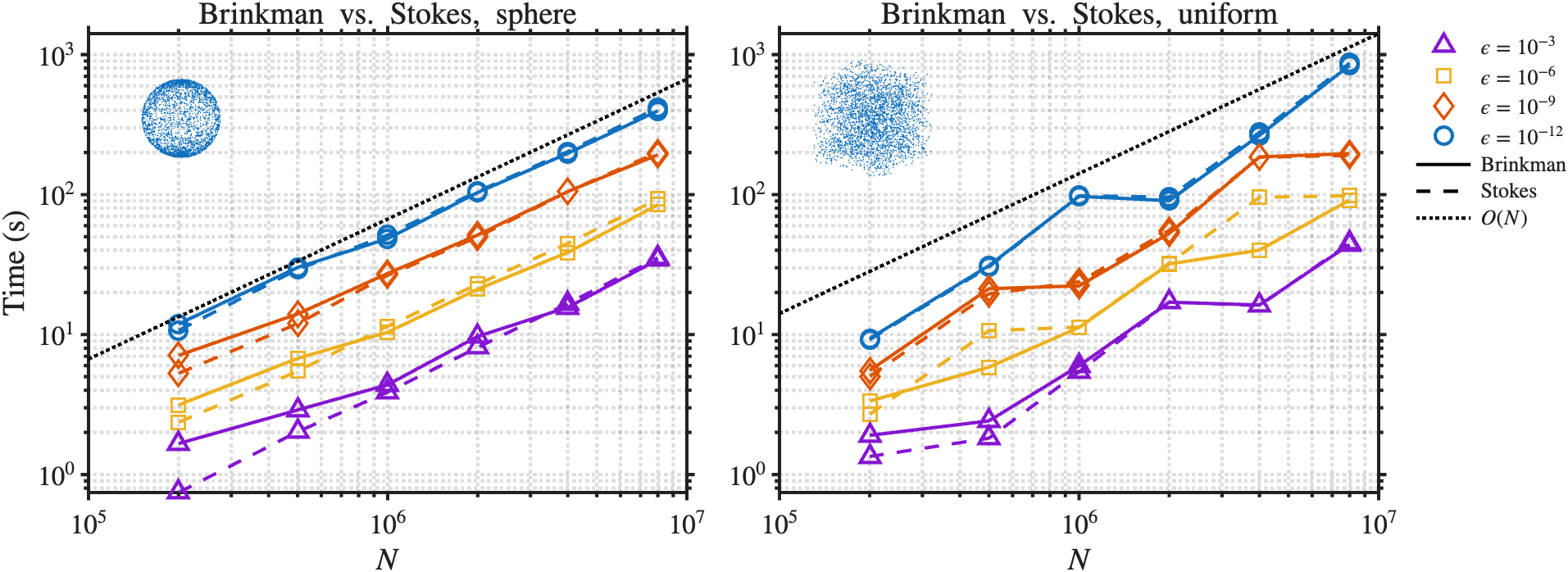}
  \begin{picture}(0,0)
    \put(-83,10){\small\bfseries (a)}
    \put(-24,10){\small\bfseries (b)}
  \end{picture}\\[5pt]
  \includegraphics[width=0.55\textwidth]{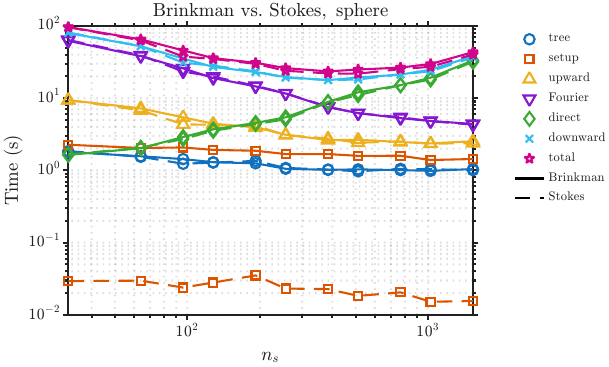}
  \begin{picture}(0,0)
    \put(-25,10){\small\bfseries (c)}
  \end{picture}
  \caption{Runtime scaling for the Brinkman-DMK and Stokes-DMK methods, both using PSWF
mollifiers. For the Brinkman method, the calibrated parameters in Table~\ref{tab:parameters} are used for
$\varepsilon\in\{10^{-3},10^{-6},10^{-9},10^{-12}\}$. For the Stokes method,
we use the parameters presented in \cite{afklintebergFastSummationStokes2026}.
(a) Perturbed sphere.
(b) Uniform volume distribution.
(c) Stage timings as a function of the leaf-size parameter $n_s$ for the
perturbed-sphere geometry with $N=10^6$, $\lambda=1$, and
$\varepsilon=10^{-6}$.}
  \label{fig:brinkman-scaling}
\end{figure}

The reported runtime includes the tree construction. The leaf-size parameter $n_s$ balances the hierarchical Fourier evaluation against the local residual kernel evaluation. Smaller values of $n_s$ give more boxes, whereas larger values increase the number of local interactions. We choose $n_s$ from preliminary timing sweeps for the hardware and compiler settings used. Fig.~\ref{fig:brinkman-scaling}(c) shows the stage timings of such a sweep for the perturbed sphere with $N=10^6$, $\lambda=1$, and $\varepsilon=10^{-6}$, where the minimum total runtime is obtained at approximately $n_s=384$. The values used in the scaling experiments are $n_s\in\{384,384,800,1200\}$ for Brinkman and $n_s\in\{384,512,800,1200\}$ for Stokes, ordered by increasing requested accuracy.

\mbox{Panels (a) and (b)} of Fig.~\ref{fig:brinkman-scaling} show the total runtime as a function of the number of particles. The Brinkman and Stokes timings behave in the same way for both point distributions, since the upward and downward passes through the tree, the proxy-grid operations, and the Fourier transforms are the same. For the sphere geometry, the runtime is close to linear over the tested range, as expected for DMK.

The main difference between the Stokes and Brinkman timings occurs in the setup stage in Fig.~\ref{fig:brinkman-scaling}(c), which contains the per-level precomputation. The overhead is small, and for large $N$ the total runtime remains similar to that of the Stokes implementation.

\subsection{Stationary sphere in a uniform Brinkman flow}
\label{sec:sphere_flow}

As a final test, we consider a stationary unit sphere in a uniform Brinkman flow with imposed far-field velocity $\bm U=(0,0,1)$.
This problem tests the Brinkman implementation in a boundary collocation setting from nearly Stokes flow to strong screening, where the disturbance is confined to a thin layer around the sphere.

The sphere surface is represented by $N$ points on a Fibonacci lattice\cite{gonzalezMeasurementAreasSphere2010}, which gives a quasi-uniform distribution with approximately equal area per point. 
Each point carries an unknown point-force strength. We determine these strengths
by requiring the sum of the imposed velocity $\bm U$ and the velocity
induced by the point forces to vanish at every surface point. This enforces
the no-slip condition on the stationary sphere and gives a linear system
for the point-force strengths~\cite{cortezComputationThreedimensionalBrinkman2010}.
The point-force strengths include equal surface quadrature weights. The singular self-interaction is approximated by integrating the Stokeslet $S_0$
over a tangent disk of area $4\pi/N$, since $S_\lambda-S_0$ is bounded near the origin.
The system is solved with GMRES to relative tolerance $10^{-10}$, with
matrix--vector products evaluated by the MATLAB DMK
implementation~\cite{dmk-matlab} using the PSWF splitting at
$\varepsilon=10^{-6}$. We consider $\lambda\in\{10^{-5},0.1,1,5,10,20\}$ with
$N\in\{2400,\allowbreak2400,\allowbreak2400,\allowbreak3491,\allowbreak13963,\allowbreak55851\}$
surface points, chosen so that the point spacing
$h_{\mathrm{surf}}\approx(4\pi/N)^{1/2}$ gives about three points per
screening length, $\lambda h_{\mathrm{surf}}\lesssim0.3$.

For reference, we compare the computed velocity along a transverse centerline
with the analytical exterior solution~\cite{popFlowSphereEmbedded1996}. This
line passes through the sphere center perpendicular to the
imposed flow direction. Let $r\geq1$ denote the distance from the sphere center,
scaled by the sphere radius, and let $u_\parallel(r)$ be the velocity component
in the direction of $\bm U$ along this line. For a unit sphere,
\begin{align}
    \frac{u_\parallel(r)}{|\bm U|}
    &=
    1
    +
    \frac{1+3\ell_\lambda+3\ell_\lambda^2}{2r^3}
    -
    \frac{3\ell_\lambda}{2r}
    e^{(1-r)/\ell_\lambda}
    \left(
        \frac{1}{\ell_\lambda}
        +
        \frac{1}{r}
        +
        \frac{\ell_\lambda}{r^2}
    \right),
    \qquad
    \ell_\lambda=\frac{1}{\lambda},
    \qquad r\geq 1.
    \label{eq:brinkman_sphere_centerline}
\end{align}

\begin{figure}[tb!]
    \centering
    \setlength{\unitlength}{1mm}
    \includegraphics[width=\textwidth]{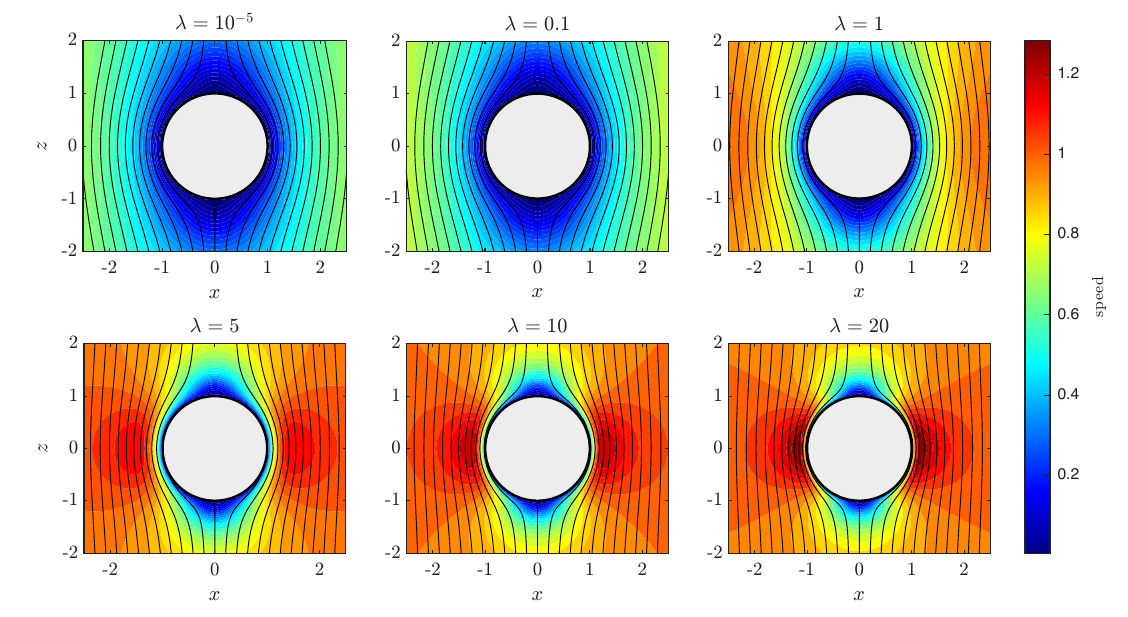}
    \\[5pt]
    \includegraphics[width=0.58\textwidth]{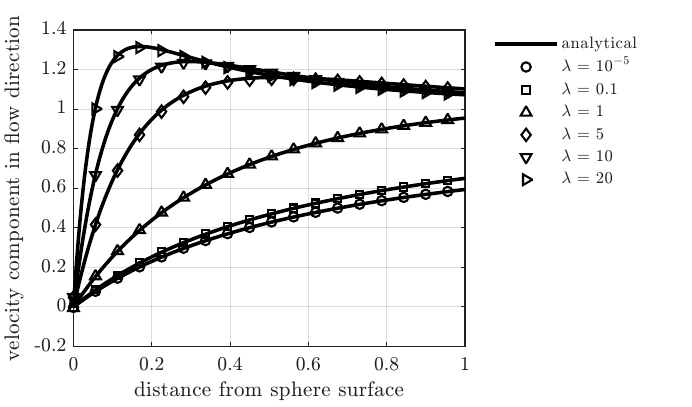}\hspace{-1.5cm}
    \caption{Stationary sphere in a uniform Brinkman flow. Top: streamlines and
    velocity magnitude in a plane through the sphere center for
    $\lambda\in\{10^{-5},0.1,1,5,10,20\}$. Bottom: velocity component along a
    transverse centerline perpendicular to the imposed flow direction for the
    same values of $\lambda$. The horizontal coordinate is the distance
    $r-1$ from the sphere surface. Solid lines show the analytical solution
    \eqref{eq:brinkman_sphere_centerline}; symbols show the numerical solution
    obtained by direct summation of the point forces computed using GMRES with DMK.}
    \label{fig:brinkman_sphere_flow}
\end{figure}

Fig.~\ref{fig:brinkman_sphere_flow} shows the computed streamlines and
velocity magnitude in a plane through the sphere center, together with the
velocity along the transverse centerline. As $\lambda$ increases,
the velocity varies rapidly in a layer of thickness $\O(\lambda^{-1})$
near the sphere surface. Outside this layer, an algebraically decaying
Darcy contribution remains. For fixed $r>1$,
\eqref{eq:brinkman_sphere_centerline} gives
$u_\parallel(r)/|\bm U|\to 1+1/(2r^3)$ as $\lambda\to\infty$.

\section{Conclusions}
\label{Conclusions}

Kernel-splitting methods for the Brinkmanlet have so far been limited to
Gaussian-based Ewald summation for triply periodic
problems~\cite{nguyenFastMethodCompute2016}. The framework presented here extends
this to PSWF- and Gaussian-based adaptive DMK and fast Ewald summation, in free space and in
periodic domains.

The analysis in Section~\ref{sec:truncation_error_estimates} shows that the Fourier
decay of the mollified kernels is governed by the mollifier and is not slowed by increasing $\lambda$. This explains the main
observation of the numerical experiments. Parameters calibrated at a single
value of $\lambda$ remain accurate without adjustment from the Stokes limit to the Darcy limit,
for both DMK and fast Ewald summation. In the strongly screened
regime, this accuracy is retained by evaluating the sharply varying Brinkmanlet
$S_\lambda$ analytically, while only the smooth
mollified part is interpolated. Since the Brinkman DMK implementation runs at essentially the
same cost as the Stokes implementation, with a small additional setup cost per
level, it can be used wherever Stokes DMK is used.
The calibrated parameters can also be used for PSWF-based Ewald summation for Stokes potentials, with $\zeta$ replaced by its limit as $\lambda\to0$, since they remain accurate down to $\lambda=10^{-15}$.

The PSWF splitting is the more efficient of the two. For the same support of the
residual kernel, it requires fewer Fourier modes and fewer proxy and window points than the
Gaussian splitting. In Table~\ref{tab:parameters} for DMK, $N_1$ is reduced by up to a
factor of two and $p$ by about $30\%$. In Table~\ref{tab:fast_ewald_parameters} for fast Ewald summation, $K_F$ is reduced by up to a factor of two and $P$ by about $20\%$. It is therefore the recommended choice.
The Gaussian splitting, on the other hand, has closed-form expressions for the
residual kernel, which may be useful in settings where explicit real-space
formulas are needed.

Since the splitting acts on the modified biharmonic kernel, it applies directly
to other kernels derived from it, such as the Brinkman stresslet. Brinkman-type operators arise at every
step of implicit-explicit (IMEX) time stepping of the Navier--Stokes equations, with
a screening parameter set by the time step. A fast summation method that is
accurate for all values of this parameter is therefore a natural building block
for integral equation methods for time-dependent viscous flow, including
volume-force formulations.

\section*{Acknowledgments}
The authors would like to thank Anna-Karin Tornberg, Adrianna Gillman, Bartosz Malman, and Emanuel Str\"om for useful discussions.

\appendix
\counterwithin*{equation}{section}
\renewcommand{\theequation}{\thesection.\arabic{equation}}

\section{Proof of Lemma~\ref{lem:Corr} for \texorpdfstring{$d=2$}{d=2}}
\label{sec:corr_decay_2d}

Here we prove the estimate $\widehat B_{\lambda}^{\mathrm{corr}}(k)=\mathcal O(k^{-7/2})$ of Lemma~\ref{lem:Corr} for $d=2$. 

Let
$F(r):=B_\lambda(r)+a+br^2$, so that $F(\tilde C)=F'(\tilde C)=0$ by
\eqref{eq:Bcorr_coeffs}. The Fourier transform of $B_{\lambda}^{\mathrm{corr}}$ is
\begin{align}
\widehat B_{\lambda}^{\mathrm{corr}}(k)
=
2\pi\int_0^{\tilde C}F(r)J_0(kr)\,r\,\d r.
\end{align}
Choose a smooth radial step function $\chi$ that equals one near $r=0$ and
vanishes for $r$ near and beyond $\tilde C$, and write
\begin{align}
F = \chi F + (1-\chi)F.
\end{align}

For the contribution near the origin, we use the real-space form
\eqref{eq:modified_biharmonic_real_space} of $B_\lambda$. In $\mathbb R^2$,
$\Delta\log r=2\pi\delta(\bx)$ and
$(\Delta-\lambda^2)K_0(\lambda r)=-2\pi\delta(\bx)$. The delta functions therefore
cancel in $\Delta B_\lambda$, which gives $\Delta B_\lambda(r)=-K_0(\lambda r)/(2\pi)$.
Applying the Laplacian once more and using $\Delta^2(a+br^2)=0$, we obtain
\begin{align}
\Delta^2F(\bx)=\delta(\bx)-\frac{\lambda^2}{2\pi}K_0(\lambda r),
\qquad r=|\bx|.
\end{align}
By the product rule, and since $\chi(\bzero)=1$,
\begin{align}
\Delta^2(\chi F)(\bx)
=
\chi\,\Delta^2F(\bx)+E(\bx)
=
\delta(\bx)
+
\underbrace{E(\bx)-\chi(r)\frac{\lambda^2}{2\pi}K_0(\lambda r)}_{=:g(\bx)},
\end{align}
where $E$ collects the terms in which at least one derivative falls on $\chi$.
These terms are supported in an annulus away from the origin, where $F$ is
smooth, so $E$ is bounded with compact support. Moreover, $K_0(\lambda r)$ has
only a logarithmic singularity at $r=0$, so $\chi K_0(\lambda r)$ is integrable.
Hence $g\in L^1(\mathbb R^2)$, so
\begin{align}
k^4\widehat{\chi F}(k)=1+\widehat g(k)
\end{align}
is bounded, and $\widehat{\chi F}(k) = \mathcal O(k^{-4})$.

For the remaining contribution, $G:=(1-\chi)F$ is smooth, vanishes near the origin,
and satisfies $G(\tilde C)=G'(\tilde C)=0$. Using
$(rJ_1(kr))'=krJ_0(kr)$ and $(J_0(kr))'=-kJ_1(kr)$,
repeated integration by parts gives, with the radial Laplacian
$\Delta G=G''+G'/r$,
\begin{align}
    \begin{split}
\int_0^{\tilde C}G(r)J_0(kr)\,r\,\d r
&=\frac{\tilde C\,G(\tilde C)J_1(k\tilde C)}{k}
+\frac{\tilde C\,G'(\tilde C)J_0(k\tilde C)}{k^2}
-\frac{\tilde C\,\Delta G(\tilde C)J_1(k\tilde C)}{k^3}
\\
&\quad
+\frac{1}{k^3}\int_0^{\tilde C}(\Delta G)'(r)J_1(kr)\,r\,\d r.
    \end{split}
\end{align}
The first two boundary terms vanish because $G(\tilde C)=G'(\tilde C)=0$.
The third does not vanish in general, since $\Delta G(\tilde C)=F''(\tilde C)$,
but it is $\mathcal O(k^{-7/2})$ because $J_1(k\tilde C)=\mathcal O(k^{-1/2})$.
Both $\Delta G$ and $(\Delta G)'$ vanish near the origin, so the estimate
$J_1(kr)=\mathcal O(k^{-1/2})$ holds uniformly on the remaining
integration interval. The right-hand side is therefore $\mathcal O(k^{-7/2})$.
Together with the contribution near the origin, this gives
$\widehat B_{\lambda}^{\mathrm{corr}}(k)=\mathcal O(k^{-7/2})$.

\section{Analytic expressions and small-\texorpdfstring{$\lambda$}{lambda} expansions}
\label{sec:small_lambda_expansions}

Several expressions in the Brinkman splitting become ill-conditioned in the
Stokes limit $\lambda\to0$. We therefore use Taylor expansions whenever the
relevant nondimensional parameter is small. We record the three-dimensional
expressions and expansions used for the modified biharmonic kernel and for the
corrected windowed coefficients.

For $\lambda r>1$, $B_\lambda$ in \eqref{eq:modified_biharmonic_real_space} and the Brinkmanlet \eqref{eq:Brinkmanlet_explicit} are evaluated as written, and the same
applies to the coefficients $a$ and $b$ in \eqref{eq:corr_coefficients_3d} for
$\lambda\tilde C>1$. Algebraically equivalent forms based on
$\operatorname{expm1}(-\lambda r)$, which are accurate for moderate $\lambda r$,
lose accuracy for large $\lambda r$ through cancellation between terms that grow
with $\lambda r$.
For small $\lambda r$, direct evaluation suffers from cancellation in these numerators.
We therefore use
\begin{align}
    B_\lambda(r)
    =
    \frac{1}{4\pi}
    \left(
        \frac{1}{\lambda}
        - \frac{r}{2}
        + \frac{\lambda r^2}{6}
        - \frac{\lambda^2 r^3}{24}
        + \frac{\lambda^3 r^4}{120}
        - \frac{\lambda^4 r^5}{720}
        + \cdots
    \right).
\end{align}
The corresponding derivative expansions are
\begin{align}
    B_\lambda'(r)
    &=
    \frac{1}{4\pi}
    \left(
        -\frac{1}{2}
        + \frac{\lambda r}{3}
        - \frac{\lambda^2 r^2}{8}
        + \frac{\lambda^3 r^3}{30}
        - \frac{\lambda^4 r^4}{144}
        + \cdots
    \right),
    \\
    B_\lambda''(r)
    &=
    \frac{1}{4\pi}
    \left(
        \frac{\lambda}{3}
        - \frac{\lambda^2 r}{4}
        + \frac{\lambda^3 r^2}{10}
        - \frac{\lambda^4 r^3}{36}
        + \cdots
    \right).
\end{align}

The formulas for the correction coefficients in
\eqref{eq:corr_coefficients_3d} require special care as $\lambda\to0$.
The coefficient $a$ contains a divergent term, while direct evaluation of
both formulas suffers from cancellation. Their expansions are
\begin{align}
    a
    &=
    -\frac{1}{4\pi\lambda}
    +\frac{\tilde C}{16\pi}
    -\frac{\lambda^2\tilde C^3}{192\pi}
    +\frac{\lambda^3\tilde C^4}{480\pi}
    -\frac{\lambda^4\tilde C^5}{1920\pi}
    + \mathcal{O}(\lambda^5),
    \\
    b
    &=
    \frac{1}{16\pi \tilde C}
    -\frac{\lambda}{24\pi}
    +\frac{\lambda^2\tilde C}{64\pi}
    -\frac{\lambda^3\tilde C^2}{240\pi}
    +\frac{\lambda^4\tilde C^3}{1152\pi}
    + \mathcal{O}(\lambda^5).
\end{align}
For $0<r<\tilde C$, the divergent terms in $B_\lambda(r)$ and $a$
cancel in the corrected kernel $B_\lambda(r)+a+br^2$.
Multiplying the resulting finite quantities by $-8\pi$ gives
\begin{align}
    -8\pi\bigl(B_\lambda(r)+a\bigr)
    &=
    r - \frac{\tilde C}{2}
    - \frac{\lambda r^2}{3}
    + \lambda^2\left(
        \frac{r^3}{12}
        + \frac{\tilde C^3}{24}
    \right)
    - \lambda^3\left(
        \frac{r^4}{60}
        + \frac{\tilde C^4}{60}
    \right)
    \notag\\
    &\quad
    + \lambda^4\left(
        \frac{r^5}{360}
        + \frac{\tilde C^5}{240}
    \right)
    + \mathcal{O}(\lambda^5),
    \\
    -8\pi b
    &=
    -\frac{1}{2\tilde C}
    +\frac{\lambda}{3}
    -\frac{\lambda^2\tilde C}{8}
    +\frac{\lambda^3\tilde C^2}{30}
    -\frac{\lambda^4\tilde C^3}{144}
    +\mathcal O(\lambda^5).
\end{align}

These expansions give a smooth Stokes limit while avoiding cancellation
between singular terms in floating-point arithmetic.

\section{Proof of Proposition~\ref{prop:gaussian_residual_bound}}
\label{sec:gaussian_residual_proof}

We first derive the integral representation \eqref{eq:gaussian_residual_integral}
and then prove the two inequalities in \eqref{eq:gaussian_residual_bound}.

By \eqref{eq:Gaussmollifier} and \eqref{eq:modbiharmonic_split_fourier},
\begin{align}
    \begin{split}
\widehat R_{B_\lambda}^{\sigma}(k)
&=
\frac{1-(1+\zeta k^2)e^{-\sigma^2k^2/4}}{k^2(k^2+\lambda^2)}
=
\frac{1}{\lambda^2}
\left(
\frac{1-e^{-\sigma^2k^2/4}}{k^2}
-
\frac{1-e^{-\sigma^2(k^2+\lambda^2)/4}}{k^2+\lambda^2}
\right)
\\
&=
\frac{\sigma^2}{\lambda^2}\int_0^{1/4} e^{-t\sigma^2k^2}
\left(1-e^{-t\sigma^2\lambda^2}\right)\d t
=
\sigma^4\int_0^{1/4}\int_0^t e^{-t\sigma^2k^2-v\lambda^2\sigma^2}\,\d v\,\d t.
    \end{split}
\end{align}
By \eqref{eq:basic_split_fourier},
$\widehat R_{S_\lambda}^{\sigma}(\bk)=(k^2\mathbb I-\bk\otimes\bk)\widehat R_{B_\lambda}^{\sigma}(k)$.
After inserting the double integral above, the only factor that depends
on $\bk$ is $(k^2\mathbb I-\bk\otimes\bk)e^{-t\sigma^2k^2}$. The inverse Fourier
transform of $\widehat R_{S_\lambda}^{\sigma}$ is therefore obtained from the inverse
transform of $(k^2\mathbb I-\bk\otimes\bk)e^{-\tau k^2}$ for $\tau=t\sigma^2$.
Here, for $\tau>0$, $e^{-\tau k^2}$ is the Fourier transform $\widehat G_\tau(k)$ of the heat kernel
$G_\tau(r)=(4\pi \tau)^{-3/2}e^{-r^2/(4\tau)}$. Since
$\nabla\otimes\nabla-\mathbb I\Delta$ corresponds to multiplication by
$k^2\mathbb I-\bk\otimes\bk$ in Fourier space, differentiating $G_\tau$ gives
\begin{align}
(\nabla\otimes\nabla-\mathbb I\Delta)G_\tau(\bx)
=
\frac{G_\tau(r)}{\tau}
\left[
\left(1-\frac{r^2}{4\tau}\right)\mathbb I
+\frac{\bx\otimes\bx}{4\tau}
\right].
\end{align}
Up to
sign, this is the time derivative of the unsteady Stokeslet, whose Fourier
transform is $(\mathbb I-\bk\otimes\bk/k^2)e^{-\tau k^2}$, see
\cite[Eqs.~(2.5) and (2.10)]{jiangIntegralEquationMethods2012}. Setting
$\tau=t\sigma^2$ and interchanging the inverse transform and the integrals over $t$
and $v$, in the sense of distributions, gives \eqref{eq:gaussian_residual_integral},
that is,
\begin{align}
R_{S_\lambda}^{\sigma}(\bx)
=
\sigma^4\int_0^{1/4}\int_0^t e^{-v\lambda^2\sigma^2}\,W(t,r)
\left[
\left(1-\frac{r^2}{4t\sigma^2}\right)\mathbb I
+\frac{\bx\otimes\bx}{4t\sigma^2}
\right]
\d v\,\d t,
\end{align}
with
\begin{align}
W(t,r)
:=
\frac{e^{-r^2/(4t\sigma^2)}}{(4\pi t\sigma^2)^{3/2}t\sigma^2}
>0.
\end{align}
For $r>0$, the integral converges absolutely because of the factor
$e^{-r^2/(4t\sigma^2)}$ in $W$.

Since $\bx\otimes\bx$ has eigenvalues $\{0,0,r^2\}$, the matrix in brackets has
eigenvalue $1-r^2/(4t\sigma^2)$ in the two tangential directions and eigenvalue $1$
in the radial direction. The tangential and radial eigenvalues of $R_{S_\lambda}^{\sigma}(\bx)$ are then
\begin{align}
\theta_\lambda(r)
&=
\sigma^4\int_0^{1/4}\int_0^t
e^{-v\lambda^2\sigma^2}\,W(t,r)
\left(1-\frac{r^2}{4t\sigma^2}\right)\d v\,\d t,
\\
\rho_\lambda(r)
&=
\sigma^4\int_0^{1/4}\int_0^t
e^{-v\lambda^2\sigma^2}\,W(t,r)\,\d v\,\d t,
\end{align}
and 
\begin{align}
\|R_{S_\lambda}^{\sigma}(\bx)\|_F^2=2\theta_\lambda(r)^2+\rho_\lambda(r)^2. 
\end{align}
Setting $\lambda=0$ gives the Stokes-limit residual kernel $R_{S_0}^{\sigma}$. For
$r\geq\sigma$ and $0<t\leq1/4$, we have $r^2/(4t\sigma^2)\geq r^2/\sigma^2\geq1$, so the
factor $1-r^2/(4t\sigma^2)$ in the integrand of $\theta_\lambda$ is nonpositive, while
the integrand of $\rho_\lambda$ is positive. Hence
$\theta_\lambda\leq0<\rho_\lambda$ for all $\lambda\geq0$ and $r\geq\sigma$. Since
$0<e^{-v\lambda^2\sigma^2}<1$ for $\lambda>0$ and $v>0$, it follows that
$|\theta_\lambda(r)|<|\theta_0(r)|$ and $\rho_\lambda(r)<\rho_0(r)$. Therefore,
\begin{align}
\|R_{S_\lambda}^{\sigma}(\bx)\|_F
<
\|R_{S_0}^{\sigma}(\bx)\|_F,
\qquad r\geq\sigma,
\end{align}
which is the first inequality in \eqref{eq:gaussian_residual_bound}.

For the second inequality, set $\tilde r=r/\sigma$. Since $\theta_0\leq0<\rho_0$ for
$r\geq\sigma$, as shown above, we have
$(\rho_0-2\theta_0)^2=\rho_0^2-4\rho_0\theta_0+4\theta_0^2\geq\rho_0^2+2\theta_0^2$, and hence
\begin{align}
\|R_{S_0}^{\sigma}(\bx)\|_F
=\sqrt{2\theta_0(r)^2+\rho_0(r)^2}
\leq \rho_0(r)-2\theta_0(r).
\end{align}
For $\lambda=0$, the inner integral $\int_0^t e^{-v\lambda^2\sigma^2}\,\d v$ in
$\theta_\lambda$ and $\rho_\lambda$ equals $t$. Inserting $W$, we get
\begin{align}
\begin{split}
\rho_0(r)-2\theta_0(r)
&=
\frac{1}{8\pi^{3/2}\sigma}\int_0^{1/4}t^{-3/2}e^{-\tilde r^2/(4t)}
\left(\frac{\tilde r^2}{2t}-1\right)\d t
\\
&=
\frac{1}{8\pi^{3/2}\sigma}\Bigl[2t^{-1/2}e^{-\tilde r^2/(4t)}\Bigr]_0^{1/4}
=
\frac{1}{2\pi^{3/2}\sigma}e^{-r^2/\sigma^2},
\end{split}
\end{align}
which proves the second inequality in \eqref{eq:gaussian_residual_bound}.

\bibliographystyle{abbrv}
\bibliography{brinkman_kernel_splitting}

\end{document}